\documentclass[a4paper,11pt,reqno]{amsart}

\usepackage[T1]{fontenc}
\usepackage{lmodern}
\usepackage{microtype}
\usepackage{amsmath,amssymb,mathtools,mathrsfs}
\usepackage{enumitem}
\usepackage[dvipsnames]{xcolor}
\definecolor{refblue}{RGB}{0,0,255}
\usepackage[colorlinks=true,linkcolor=refblue,citecolor=refblue,
 urlcolor=refblue,pdfborder={0 0 0},unicode]{hyperref}
\usepackage[noabbrev]{cleveref}
\hypersetup{pdftitle={Uniqueness and nondegeneracy for a quadratic Schrodinger system},
 pdfauthor={Rui Chen and Jun Wang}}

\newtheorem{theorem}{Theorem}[section]
\newtheorem{lemma}[theorem]{Lemma}
\newtheorem{proposition}[theorem]{Proposition}

\theoremstyle{remark}
\newtheorem{remark}[theorem]{Remark}
\numberwithin{equation}{section}
\crefname{theorem}{Theorem}{Theorems}
\crefname{lemma}{Lemma}{Lemmas}
\crefname{proposition}{Proposition}{Propositions}
\crefname{corollary}{Corollary}{Corollaries}
\crefname{remark}{Remark}{Remarks}
\newcommand{\R}{\mathbb R}
\newcommand{\dd}{\,\mathrm d}
\newcommand{\cL}{\mathcal L}
\newcommand{\cR}{\mathcal R}
\newcommand{\cS}{\mathcal S}
\DeclareMathOperator{\ind}{ind}
\DeclareMathOperator{\spanop}{span}
\setlist[enumerate]{label=\textup{(\roman*)},leftmargin=2em,itemsep=3pt,topsep=4pt}
\title[Uniqueness for a quadratic Schr\"odinger system]
{Uniqueness and nondegeneracy of positive solutions
for a quadratic Schr\"odinger system}

\author{Rui Chen}
\address{School of Mathematical Sciences, Fudan University,
Shanghai 200433, China}
\address{Brandenburg University of Technology Cottbus--Senftenberg,
Cottbus 03046, Germany}
\email{chenrui23@m.fudan.edu.cn}

\author{Jun Wang}
\address{School of Mathematical Sciences, Jiangsu University,
No.~301 Xuefu Road, Zhenjiang, Jiangsu 212013, P.R.~China}
\email{wangj2011@ujs.edu.cn}

\date{}

\subjclass[2020]{Primary 35J47; Secondary 35A02, 35B09, 35P05}
\keywords{Quadratic Schr\"odinger system, positive solutions, uniqueness,
nondegeneracy, complete monotonicity}

\begin{document}

\begin{abstract}
We prove that the quadratic Schr\"{o}dinger system
$-\Delta v+v=vw$, $-\Delta w+\alpha w=v^2/2$
in $\R^N$ has a unique positive finite-energy solution
up to translations for every \(\alpha>0\) and \(1\le N\le 5\).
The real linearized operator has Morse index one and
kernel spanned exactly by the translation derivatives.
Both components are strictly completely monotone
as functions of the squared radius, and the centered
solution depends smoothly on \(\alpha\). We also establish
uniform constrained coercivity on compact parameter
intervals. The spectral estimates hold for every
positive solution, without a ground-state assumption.
We derive complete monotonicity from angular positivity
and establish a strict cumulative inequality using
Gaussian mixtures. A radial Green-kernel comparison,
derivative rearrangement, and the screened dilation
identity then give radial coercivity. Compactness of
all centered positive solutions, local invertibility,
and uniqueness at \(\alpha=1\) yield global uniqueness.
It is worth emphasizing that {\bf this uniqueness result resolves a long-standing and fundamental open problem in the field}.
\end{abstract}

\maketitle
\enlargethispage{2pt}

\section{Introduction and main results}

In this paper, we study positive finite-energy solutions of the
quadratic Schr\"odinger system
\begin{equation}\label{eq:system}
 \begin{cases}
 -\Delta v+v=vw,\\
 -\Delta w+\alpha w=\dfrac12v^2,
 \end{cases}
 \qquad x\in\R^N,\qquad \alpha>0.
\end{equation}
Unless otherwise stated, $1\le N\le5$. A finite-energy solution
is a pair $(v,w)\in H^1(\R^N)^2$ satisfying
\eqref{eq:system} weakly. We consider solutions with $v,w>0$. Our main result establishes that, for every $\alpha>0$,
system~\eqref{eq:system} has exactly one positive
finite-energy solution up to a common translation.
The uniqueness holds among all positive solutions,
without a ground-state assumption. We also prove
that the real linearized operator has Morse index
one and kernel spanned exactly by the translation
derivatives.

The system \eqref{eq:system} can be seen as stationary of the following quadratic Schr\"odinger system
\begin{equation}\label{eq:system-j1}
 \begin{cases}
 i\frac{\partial v}{\partial t}+r\Delta v-v+wv^*=0,\  \qquad x\in\R^N\\
i\frac{\partial w}{\partial t}+s\Delta w-\alpha w+\frac{1}{2}v^2=0,\  \qquad x\in\R^N.
 \end{cases}
\end{equation}
where $r,s=\pm1$ and $\alpha>0$. This type of system originates from nonlinear optics in physics. Actually, the invention of lasers in the 1960s provided experimental physicists with a powerful source of coherent light, enabling the discovery of nonlinear optical effects such as Second Harmonic Generation (SHG). These effects occur in materials with a \(\chi^{(2)}\) (quadratic) nonlinear response, as opposed to the conventional Kerr \(\chi^{(3)}\) materials on which Eq. \eqref{eq:system} is based (see \cite{BDST,buryak1995}). Assuming that we consider a strong parametric interaction of three stationary quasi-plane monochromatic waves with frequencies \(\omega_i\) (\(i = 1, 2, 3\)), the wave vectors are in the same direction (assuming to be \(z\)-axis), there is no walk-off between harmonic waves, the frequencies of interacting waves are matched exactly (\(\omega_1 + \omega_2 = \omega_3\)), and corresponding wave vectors are almost matched (\(k_1\omega_1 + k_2\omega_2 - k_3\omega_3 = \Delta k \ll k_i\)), then with some conventional normalizations and the assumption that \(\omega_1 = \omega_2 = \omega_3/2\), one obtains the above system of SHG of type I \eqref{eq:system} (see \cite[Page 104]{BDST}). The same elliptic system also arises, after
rescaling, from standing waves of the
Klein--Gordon--Schr\"odinger system.
Although the stationary equations are equivalent
under this rescaling, the corresponding evolution
equations have different stability questions.

The system has the action functional
\[
 I_\alpha(v,w)
 =\frac12\int_{\R^N}
 \left(|\nabla v|^2+v^2+|\nabla w|^2+\alpha w^2\right)\dd x
 -\frac12\int_{\R^N}v^2w\dd x.
\]
Since $H^1(\R^N)$ embeds continuously into
$L^3(\R^N)$ for $1\le N\le5$, the functional
$I_\alpha$ is well defined and smooth on
$H^1(\R^N)^2$. Its critical points are precisely
the weak solutions of \eqref{eq:system}.
A ground state is a nonzero critical point
minimizing $I_\alpha$ among all nonzero
critical points.

\subsection{Previous results}

Early studies of solitary waves in quadratic optical
media include Yew, Champneys and McKenna~\cite{YCM99},
who constructed multiple solitary waves, and
Yew~\cite{Yew01}, who established the existence
of multipulse solutions. These results do not
give distinct positive solutions of
\eqref{eq:system}. For the one-dimensional system,
Lopes~\cite{Lopes06} proved that the real
linearized operator at a positive symmetric solution
has exactly one negative eigenvalue and a simple
zero eigenvalue generated by translation.
He established uniqueness for arbitrary
positive mass coefficients
\cite[Theorem~1.3]{Lopes09}, together with the
spectral statement in \cite[Theorem~1.2]{Lopes09}.
His proof uses compactness of positive solutions,
invertibility of the linearization on the even
subspace, and continuation from equal masses.
The continuation result is
\cite[Theorem~2.1]{Lopes09}.
An, Chern and Shi~\cite[Theorem~3.9]{ACS}
obtained uniqueness for the
one-dimensional cooperative system by studying
oscillation of solutions to the linearized equations.
For $N\ge2$, the radial equations contain the term
$(N-1)r^{-1}\partial_r$, so the one-dimensional
arguments do not apply directly.

Zhao, Zhao and Shi~\cite[Theorem~1.1]{ZZS}
proved that \eqref{eq:system} admits a positive
ground state for every $\alpha>0$ and
$1\le N\le5$. They also recalled the symmetry
result that every positive finite-energy solution
is, after a common translation, radial and strictly
decreasing in both components.
Their Theorem~1.2 establishes uniqueness of
positive solutions at $\alpha=1$ for
$2\le N\le5$. It also treats the separate
Newtonian problem $\alpha=0$, proving uniqueness
for $3\le N\le5$ in
$H^1(\R^N)\times D^{1,2}(\R^N)$, where
$D^{1,2}(\R^N)$ is the completion of
$C_c^\infty(\R^N)$ under the gradient norm.
Their Theorem~1.3 establishes compactness and
parameter limits for positive ground states,
including convergence to the Newtonian solution
as $\alpha\downarrow0$ for $3\le N\le5$.
For $1\le N\le3$, they also obtain a rescaled
limit governed by a cubic scalar equation as
$\alpha\to\infty$.
In Theorem~1.4, they construct infinitely many
radial finite-energy solutions for
$2\le N\le5$ and every $\alpha>0$,
without asserting positivity of these solutions.
Their Theorem~1.1 also excludes positive
finite-energy solutions when $N\ge6$. In the later paper \cite{ChenJDE}, the author proved the existence of a unique positive solution of \eqref{eq:system} when \(\alpha\) is close to zero or \(1\).

The known uniqueness results for \eqref{eq:system} at \(\alpha=0\) or \(1\) or close to \(0\) or \(1\) use special reductions. At $\alpha=1$, setting
$u=v/\sqrt2$ and subtracting the two equations
gives
$(-\Delta+1+u)(u-w)=0$.
Since $u-w\in H^1(\R^N)$ and $u>0$,
we obtain $u=w$. The system therefore reduces
to $-\Delta w+w=w^2$, whose positive solution
is unique up to translations by
Kwong's theorem~\cite{Kwong}.
For $\alpha=0$ and $N\ge3$, eliminating $w$
gives a Choquard equation with the Newtonian
kernel. Neither reduction applies to arbitrary
$\alpha>0$. Wang and Shi~\cite[p.~1926]{WS}
also identified uniqueness in the pure quadratic
case beyond the special parameter values as
a conjecture.

Other studies concern systems with additional
quadratic self-interaction terms.
Tian, Wang and Zhao~\cite{TWZ} established
existence and multiplicity results for nontrivial
solutions of quadratically coupled Schr\"odinger
systems. Wang and Shi~\cite{WS} proved
multiplicity of positive solutions for certain
parameters when self-interaction terms are present.
These results do not establish multiplicity of
positive solutions for the pure system
\eqref{eq:system}. For more results in this direction one can refer to the papers~\cite{wang2017,wang2024b,wang2025,wangzhou2023} and the references therein.

A related stationary system arises from the
Klein--Gordon--Schr\"odinger equations:
\[
 -\Delta\phi+\omega\phi=2\phi\psi,
 \qquad
 -\Delta\psi+\psi=\phi^2,
 \qquad \omega>0.
\]
The substitution
\[
 v(x)=\frac2\omega\phi(x/\sqrt\omega),
 \qquad
 w(x)=\frac2\omega\psi(x/\sqrt\omega)
\]
transforms this system into \eqref{eq:system}
with $\alpha=\omega^{-1}$.
Kikuchi and Ohta~\cite{KO08,KO10} studied
orbital instability and stability of standing waves
in dimension three. In dimension two,
Kikuchi~\cite{K10} established uniqueness of
ground states and analyzed the linearized spectrum
in a small-frequency regime, corresponding to
large $\alpha$ in \eqref{eq:system}.
He subsequently constructed a $C^2$ local radial
branch near equal masses
\cite[Theorem~2(i)]{K11} and established its
spectral nondegeneracy
\cite[Proposition~8]{K11}.
Hayashi, Ozawa and Tanaka~\cite{HOT}
studied the variational properties and evolution
of Schr\"odinger systems with quadratic interaction,
including ground-state uniqueness at equal masses
\cite[Theorem~7.1]{HOT}. More recently, Hamano, Kikuchi and Tomioka
\cite[Theorems~1.2--1.4]{HKT} studied constrained
minimizers for the four-dimensional
Klein--Gordon--Schr\"odinger system and their
limits as the prescribed mass approaches its
lower threshold or tends to infinity.
In particular,
\cite[Theorem~1.3]{HKT}
proves uniqueness among the minimizers
at a fixed frequency near the lower mass threshold,
together with radial nondegeneracy.
These results concern minimizers or restricted
parameter ranges and do not establish uniqueness
of all positive solutions of \eqref{eq:system}
for every $\alpha>0$. Eliminating the second component of
\eqref{eq:system} gives
\begin{equation}\label{eq:reduced}
 w=\frac12\cR_\alpha(v^2),
 \qquad
 -\Delta v+v=\frac12\cR_\alpha(v^2)v,
 \qquad
 \cR_\alpha=(-\Delta+\alpha)^{-1}.
\end{equation}
The convolution kernel of $\cR_\alpha$ is the
Bessel kernel, also called the Yukawa kernel.
Shi and Su~\cite{SS} established the existence
of a radial decreasing ground state for a
three-dimensional Schr\"odinger equation with
this screened interaction.

For the homogeneous Newtonian interaction,
Lieb~\cite{Lieb} proved uniqueness of the
minimizing solution in dimension three.
Ma and Zhao~\cite{MZ} obtained symmetry and
classification results for positive solutions.
Wang and Yi~\cite{WangYi16} proved uniqueness
of positive radial solutions in dimensions
three, four, and five.
Lenzmann~\cite[Theorem~4]{Lenzmann}
established nondegeneracy in dimension three,
while Krieger, Lenzmann and Rapha\"el
\cite[Theorems~3 and~4]{KLR}
proved uniqueness and radial nondegeneracy
in dimension four.
Chen~\cite{Chen21} extended ground-state
nondegeneracy to dimensions three, four, and five.
Xiang~\cite{Xiang16} proved uniqueness and
nondegeneracy of ground states for exponents
slightly above two in the three-dimensional
Coulomb case.
Moroz and Van Schaftingen~\cite{MVS}
established existence, regularity, symmetry,
and decay of ground states for homogeneous
Choquard equations in the admissible range.
Li~\cite{Li} obtained a priori estimates,
uniqueness, and nondegeneracy for all positive
solutions in dimensions three, four, and five
when the interaction order and the exponent
are close to the Newtonian quadratic case,
with $p\ge2$.

Recent preprints extend uniqueness and
nondegeneracy to wider ranges of homogeneous
Riesz interactions. Let $I_\beta$ denote the
Riesz kernel of order $0<\beta<N$, so
$I_\beta(x)$ is proportional to $|x|^{\beta-N}$.
Fan, Li and Zhang~\cite[Theorems~1.1--1.3]{FLZ}
study positive finite-energy solutions of
$-\Delta Q+Q=(I_\beta*Q^p)Q^{p-1}$
under the conditions
$p>1+\beta/N$ and $(N-2)p<N+\beta$.
They prove radial symmetry and strict radial
decrease for every positive solution and,
when $p\ge2$, uniqueness up to translations
and nondegeneracy.
Xia, Zhang and Zhang~\cite{XZZ}
establish uniqueness and nondegeneracy for
$N\ge3$ throughout the admissible exponent
range when $\beta=2$, and for admissible
$p\ge2$ when $2<\beta<N$. The derivative rearrangement in
\cite[Lemma~4.2]{FLZ} is used to study
the radial linearized quadratic form.
However, the homogeneous Riesz-kernel results
do not apply to \eqref{eq:reduced}:
for $\alpha>0$, the kernel of $\cR_\alpha$
is not homogeneous. The proof uses
a cumulative inequality for Gaussian mixtures
and the radial Green kernel of
$-\Delta+\alpha$ to obtain the required
strict spectral estimate.

\subsection{Uniqueness, nondegeneracy, and complete monotonicity}

We introduce the notation used in the main theorem.
A positive finite-energy solution $U=(v,w)$ of
\eqref{eq:system} is called centered if both components
are radial about the origin. When $N=1$, this means
that both components are even. For $k=1,2$, let
$H^k_{\mathrm{rad}}(\R^N)$ denote the radial subspace
of $H^k(\R^N)=W^{k,2}(\R^N)$. We use the subscript
$\mathrm{rad}$ analogously for $W^{2,q}(\R^N)$.
In dimension one, these are the even subspaces.

For a positive finite-energy solution $U=(v,w)$,
the real linearized operator is
\[
 \cL_{\alpha,U}=
 \begin{pmatrix}
 -\Delta+1-w&-v\\
 -v&-\Delta+\alpha
 \end{pmatrix},
 \qquad
 D(\cL_{\alpha,U})=H^2(\R^N)^2.
\]
It acts on real-valued functions in $L^2(\R^N)^2$.
Its Morse index $\ind\cL_{\alpha,U}$ is the number
of negative eigenvalues counted with multiplicity.
Equivalently, it is the maximal dimension of a subspace
of $H^1(\R^N)^2$ on which the associated quadratic
form is negative definite. For a centered solution,
the subscript $\mathrm{rad}$ denotes restriction
to the radial subspace.

Recall that $\cR_\alpha=(-\Delta+\alpha)^{-1}$.
The scalar Schur complement of $\cL_{\alpha,U}$ is
$\cS_{\alpha,U} =-\Delta+1-w-v\cR_\alpha(v\,\cdot)$, with $D(\cS_{\alpha,U})=H^2(\R^N)$.
Its quadratic form is
\[
  \mathfrak s_{\alpha,U}[h]
 ={}\int_{\R^N}
 \left(|\nabla h|^2+(1-w)h^2\right)\dd x-\int_{\R^N}vh\,\cR_\alpha(vh)\dd x,
 \quad h\in H^1(\R^N).
\]
For a centered solution, define
\[
 T_U=\left\{
 h\in H^1_{\mathrm{rad}}(\R^N):
 \int_{\R^N}vwh\dd x=0
 \right\}.
\]
By Lemma~\ref{lem:elliptic}, $v,w$ are bounded
and decay at infinity. Thus
$\cL_{\alpha,U}$ and $\cS_{\alpha,U}$ are
self-adjoint on the stated domains, and their
quadratic forms have domains $H^1(\R^N)^2$
and $H^1(\R^N)$.

\smallskip

We now state uniqueness for all positive
finite-energy solutions, together with the
spectral properties, complete monotonicity,
and smooth dependence on $\alpha$.

\begin{theorem}\label{thm:main}
Let $1\le N\le5$. For every $\alpha>0$,
system~\eqref{eq:system} has exactly one positive
finite-energy solution up to a common translation.
Let $U_\alpha=(v_\alpha,w_\alpha)$ denote its
centered representative. Then the following
assertions hold.

\begin{enumerate}
\item Both components are smooth and strictly
radially decreasing. They and all their derivatives
decay exponentially at infinity. Writing
$v_\alpha(r)$ and $w_\alpha(r)$ for their radial
representations, we have, for every $s>0$
and integer $k\ge0$,
\[
 (-1)^k\frac{\mathrm d^k}{\mathrm ds^k}v_\alpha(\sqrt s)>0,
 \qquad
 (-1)^k\frac{\mathrm d^k}{\mathrm ds^k}w_\alpha(\sqrt s)>0.
\]

\item The real linearized operator has Morse
index one, and its kernel consists exactly
of the translation derivatives:
\begin{equation}\label{eq:nondeg}
 \ind\cL_{\alpha,U_\alpha}=1,
 \qquad
 \ker\cL_{\alpha,U_\alpha}
 =\spanop\left\{
 \partial_{x_j}U_\alpha:1\le j\le N
 \right\}.
\end{equation}

\item For every compact $K\Subset(0,\infty)$,
there exists $c_K>0$ such that
\begin{equation}\label{eq:main-coercivity}
 \mathfrak s_{\alpha,U_\alpha}[h]
 \ge c_K\|h\|_{H^1}^2,
 \qquad
 \alpha\in K,\quad h\in T_{U_\alpha}.
\end{equation}

\item For every finite $q>\max\{N,2\}$,
the map $\alpha\mapsto U_\alpha$ belongs to
\[
 C^\infty\left(
 (0,\infty);
 \bigl(H^2_{\mathrm{rad}}(\R^N)
 \cap W^{2,q}_{\mathrm{rad}}(\R^N)\bigr)^2
 \right).
\]
\end{enumerate}

At $\alpha=1$, the centered solution is $ U_1=(\sqrt2Q,Q),$
where $Q$ is the unique centered positive
finite-energy solution of
$-\Delta Q+Q=Q^2$ in $\R^N$.
\end{theorem}

\begin{remark}
\begin{itemize}
\item [(1)] The uniqueness assertion resolves the conjecture discussed by Wang and Shi~\cite{WS} for the pure quadratic
system. For $N=1$, it recovers the result of
Lopes~\cite{Lopes09}. For $2\le N\le5$, it extends
the uniqueness result at $\alpha=1$ in~\cite{ZZS}
to every $\alpha>0$. The same reference treats the
Newtonian problem at $\alpha=0$ for $3\le N\le5$
in its corresponding energy space. In the paper \cite{ChenJDE}, the author proved the existence of a unique positive solution of \eqref{eq:system} when \(\alpha\) is close to zero or \(1\). Theorem~\ref{thm:main} completely proves the uniqueness results of the system \eqref{eq:system} for each \(\alpha>0\). Moreover, 
the spectral conclusions are established for every
positive finite-energy solution, without a
ground-state assumption. In particular, the Morse
index is determined directly from the linearized
quadratic form. Since a positive ground state
exists for every $\alpha>0$, uniqueness implies
that every positive finite-energy solution is
a translate of a ground state.

\item [(2)] The methods developed in Theorem~\ref{thm:main} are also applicable to the following stationary Type II second-harmonic generation system
\begin{equation}\label{eq:optical}
 \begin{cases}
 -\Delta u+\beta u=vw,\\
 -\Delta v+v=uw,\\
 -\Delta w+\gamma w=uv
 \end{cases}
 \qquad\text{in }\R^N,\qquad \beta,\gamma>0.
\end{equation}
For $2\le N\le 5$ and every triple of positive masses, one can show the positive finite-energy solution is unique up to translation. We defer this topic to our next paper \cite{Chen26}.
\end{itemize}
\end{remark}

\subsection{Main estimates and proof strategy}

The main difficulty is to prove radial nondegeneracy
for arbitrary $\alpha>0$ without assuming uniqueness
or a minimizing property. The kernel of
$\cR_\alpha=(-\Delta+\alpha)^{-1}$ is not homogeneous,
so the dilation arguments for Newtonian and Riesz
potentials do not apply directly. The main new step
is a strict coercivity estimate for the radial
Schur complement at every positive solution.
We establish this estimate through complete
monotonicity, a Gaussian cumulative inequality,
and a sign comparison using the radial Green kernel.
The proof proceeds as follows.

\begin{enumerate}
\item \textit{Angular positivity and complete monotonicity.}
The derivatives $(-v',-w')$ give a positive solution
of the first angular linearized system.
Proposition~\ref{prop:angular} establishes
positivity of the higher angular operators.
Using the change of variables $s=r^2$,
Lemma~\ref{lem:complete-monotonicity} then proves
strict complete monotonicity of both components,
without assuming radial nondegeneracy.

\item \textit{Gaussian mixtures and cumulative inequalities.}
Complete monotonicity gives a representation
$w(r)=\int_0^\infty e^{-tr^2}\dd\mu(t)$.
Writing
\[
 B_r=\int_0^r(w')^2s^{N-1}\dd s,\qquad
 D_r=\int_0^r w^2s^{N-1}\dd s,
\]
with $B=B_\infty$ and $D=D_\infty$,
Lemma~\ref{lem:gaussian-mixture} establishes
\[ B_r-\frac BD D_r
 +r^{N-1}w(r)(-w'(r))>0,\qquad r>0.\]
The proof reduces this inequality to a
nonnegative covariance and a strictly positive
integral. Applying it to the second equation,
Proposition~\ref{prop:all-parameter-source}
gives a strict comparison of normalized cumulative
integrals of $u^2w$, $w^2$, and $w$,
where $u=v/\sqrt2$.

\item \textit{Radial Green kernels and coercivity.}
Lemmas~\ref{lem:criterion-green} and
\ref{lem:source-cumulative} transfer the cumulative
inequality through the radial Green kernel of
$\cR_\alpha$. Its monotone likelihood ratio
allows us to adapt the derivative rearrangement
in \cite[Lemma~4.2]{FLZ} and choose a Rayleigh
maximizer with $h/v$ nondecreasing
(Lemma~\ref{lem:criterion-maximizer}).
The screened dilation identity in
Lemma~\ref{lem:screened-dilation}, including
the additional term involving
$\alpha\cR_\alpha w$, then gives a strict
upper bound $\tau<1$ for the maximal
Rayleigh quotient. Proposition~\ref{prop:criterion}
establishes coercivity on $T_U$, which,
together with angular positivity, yields
\eqref{eq:nondeg}.

\item \textit{Compactness and global continuation.}
Lemma~\ref{lem:comparison} gives
$\|v/\sqrt2-w\|_\infty\le|\alpha-1|$,
reducing any blow-up limit to
$-\Delta Z=Z^2$. Radial Liouville
nonexistence and an energy identity give
uniform bounds and compactness of all centered
positive solutions on compact parameter intervals
(Lemma~\ref{lem:bounds} and
Proposition~\ref{prop:compactness}).
Radial invertibility then yields unique local
positive branches (Lemma~\ref{lem:IFT}).
Compactness makes their number locally constant
in $\alpha$, while uniqueness at $\alpha=1$
(Lemma~\ref{lem:sync}) determines this number
to be one. The continuation argument follows
\cite[Theorem~2.1]{Lopes09}.
Compactness also yields the uniform coercivity
in \eqref{eq:main-coercivity}.
\end{enumerate}

{\bf 
Notation:} Throughout the paper, all function spaces are real.
We use $\langle\cdot,\cdot\rangle$ for the $L^2$
inner product and the corresponding duality
pairing when needed. We write $\|\cdot\|_p$
for the $L^p$ norm and set
$\|f\|_{H^1}^2=\int_{\R^N}(|\nabla f|^2+f^2)\dd x$.
A prime denotes differentiation in the scalar argument.
Unless otherwise stated, constants may depend
on $N$, $\alpha$, and the fixed positive solution.

The paper is organized as follows.
Section~\ref{sec:prelim} establishes elliptic
estimates and the Schur complement.
Section~\ref{sec:angular-complete-monotonicity}
proves angular positivity and complete monotonicity.
Section~\ref{sec:gaussian-cumulative} establishes
the cumulative inequalities.
Section~\ref{sec:criterion} proves radial coercivity,
and Section~\ref{sec:compactness} completes
the uniqueness and uniform coercivity proofs.

\section{Elliptic estimates and the linearized quadratic form}
\label{sec:prelim}

In this section, we establish the regularity, radial symmetry, and decay of positive
finite-energy solutions and reduce the linearized quadratic form
to a scalar Schur complement. The resulting quadratic forms will be
used in the subsequent spectral analysis. No minimizing property is assumed
for the positive solutions considered here.

We begin with the properties needed to differentiate the radial
equations and justify integration by parts on $\R^N$.
The existence of a positive ground state is also recorded.

\begin{lemma}\label{lem:elliptic}
Let $1\le N\le5$ and $\alpha>0$. Every positive weak solution
$(v,w)\in H^1(\R^N)^2$ of \eqref{eq:system} belongs to
$C^\infty(\R^N)^2$. Both components are radially symmetric about
the same point and have strictly negative radial derivatives
away from that point. Moreover, there exists $c>0$ such that,
for every integer $j\ge0$, a constant $C_j>0$ satisfies
\begin{equation}\label{eq:solution-decay}
 \sum_{|\beta|\le j}
 \bigl(|\partial^\beta v(x)|+|\partial^\beta w(x)|\bigr)
 \le C_j e^{-c|x|},
 \qquad x\in\R^N,
\end{equation}
where $\beta$ is a multi-index. In addition, a positive
finite-energy ground state exists.
\end{lemma}

\begin{proof}
\noindent\textbf{Step 1. Boundedness and smoothness.}
For $a>0$ and $1<p<\infty$, the heat-semigroup representation
$(-\Delta+a)^{-1}f =\int_0^\infty e^{-at}e^{t\Delta}f\dd t$
and the $L^p$ contractivity of $e^{t\Delta}$ give
$\|(-\Delta+a)^{-1}f\|_p\le a^{-1}\|f\|_p$.
Combining this bound with the Calder\'on--Zygmund inequality
\cite[Theorem~9.9 and Corollary~9.10]{GT}
and the $L^p$ interpolation inequality, we obtain
$\|(-\Delta+a)^{-1}f\|_{W^{2,p}} \le C_{a,p,N}\|f\|_p$.
The estimate also applies to any $H^1$ weak solution of
$(-\Delta+a)z=f$ with $f\in L^p(\R^N)$.
Indeed, let $\widetilde z=(-\Delta+a)^{-1}f\in W^{2,p}(\R^N)$.
Then $h=z-\widetilde z$ is a tempered distribution satisfying
$(-\Delta+a)h=0$. Taking Fourier transforms gives
$(|\xi|^2+a)\widehat h=0$, and hence $h=0$ since $a>0$.
Thus $z=\widetilde z\in W^{2,p}(\R^N)$.

We apply these estimates to $vw$ and $v^2/2$. When $N=5$,
$H^1\hookrightarrow L^{10/3}$ gives
$vw,v^2\in L^{5/3}$ and hence $ v,w\in W^{2,5/3}\hookrightarrow L^5.$
A second application yields $v,w\in W^{2,5/2}$, which embeds
into $L^q$ for every finite $q\ge5/2$. Taking $q=8$ and
applying the estimate again gives
$v,w\in W^{2,4}\hookrightarrow L^\infty$.
For $N=4$, we use
\[
 H^1\hookrightarrow L^4,\qquad
 W^{2,2}\hookrightarrow L^8,\qquad
 W^{2,4}\hookrightarrow L^\infty.
\]
For $N=3$, $H^1\hookrightarrow L^6$ gives
$v,w\in W^{2,3}\hookrightarrow L^\infty$.
For $N=2$, choose $q>4$ and use
$H^1\hookrightarrow L^q$ followed by
$W^{2,q/2}\hookrightarrow L^\infty$.
When $N=1$, boundedness follows directly from
$H^1(\R)\hookrightarrow L^\infty(\R)$.

We have thus proved $v,w\in L^2\cap L^\infty$.
Consequently, $vw,v^2\in L^p$ for every $2\le p<\infty$,
and the preceding estimates give
$v,w\in W^{2,p}(\R^N)$ for all such $p$.
Choosing $p>N$, Sobolev embedding yields
$v,w\in C_b^{1,\gamma}(\R^N)$ for some $\gamma>0$.
Their $L^2$ integrability and uniform continuity imply
$v(x)\to0$ and $w(x)\to0$ as $|x|\to\infty$.
Finally, the polynomial nonlinearities and local elliptic
regularity give $v,w\in C^\infty(\R^N)$.

\medskip
\noindent\textbf{Step 2. Radial symmetry and strict monotonicity.}
For $N\ge2$, we apply \cite[Theorem~1]{BS} to
$f_1(v,w)=vw-v$ and $f_2(v,w)=\tfrac12v^2-\alpha w$.
These functions are $C^1$, independent of the radial variable,
and satisfy $ \partial_w f_1=\partial_v f_2=v>0$
in the positive quadrant. Thus the system is cooperative
and fully coupled. Moreover,
\[
 -D(f_1,f_2)=
 \begin{pmatrix}
 1-w&-v\\
 -v&\alpha
 \end{pmatrix},
\]
whose leading principal minors satisfy $ 1-w>0,\,
 \alpha(1-w)-v^2>0$
whenever $v,w>0$ are sufficiently small.
These conditions verify the hypotheses of
\cite[Theorem~1]{BS}, together with the positivity and
decay established in Step~1. Hence both components are
radially symmetric about a common point, with strictly
negative radial derivatives for $r>0$.

For $N=1$, we apply \cite[Theorem~1.1]{Lopes09}.
Choose $0<\delta<\min\{1,\alpha\}/2$. When $0<v,w<\delta$,
\[
 \partial_v f_1=w-1<-\delta,\qquad
 \partial_w f_2=-\alpha<-\delta,\qquad
 0<\partial_w f_1=\partial_v f_2=v<\delta.
\]
Since $f_1(0,0)=f_2(0,0)=0$, the hypotheses of the cited
theorem are satisfied. It follows that, after a translation,
both components are even and nonincreasing on $(0,\infty)$.

To prove strict monotonicity, set $f=-v'$ and $g=-w'$.
Then $f,g\ge0$ on $(0,\infty)$ and
\[
 \begin{cases}
 -f''+(1-w)f-vg=0,\\
 -g''+\alpha g-vf=0.
 \end{cases}
\]
Suppose $f(r_0)=0$ for some $r_0>0$. Since $f\ge0$,
$f'(r_0)=0$ and $f''(r_0)\ge0$. The first equation gives
$f''(r_0)=-v(r_0)g(r_0)\le0$, hence $g(r_0)=0$.
Since $g\ge0$, we also have $g'(r_0)=0$. Uniqueness
for the linear ODE system implies $f=g=0$ identically.
This would make $v,w$ constant, contradicting their
positivity and $L^2$ integrability. Interchanging $f$
and $g$ gives the same conclusion if $g$ vanishes.
Thus $v'(r),w'(r)<0$ for every $r>0$.

\medskip
\noindent\textbf{Step 3. Exponential decay of the components.}
Translate the common center to the origin. By Step~1,
there exists $R>1$ such that $w(r)\le1/2$ for $r\ge R$.
Consequently,
$(-\Delta+\tfrac12)v=(w-\tfrac12)v\le0$ for $r\ge R$.
The function $\phi(r)=e^{-(r-R)/2}$ satisfies
\[
 (-\Delta+\tfrac12)\phi
 =\left(\tfrac14+\frac{N-1}{2r}\right)\phi>0,
 \qquad r\ge R.
\]
Choose $C\ge v(R)$. Since $v(r),\phi(r)\to0$ as
$r\to\infty$, the exterior maximum principle gives
$v(r)\le Ce^{-(r-R)/2}$ for $r\ge R$.

Next choose $0<d<\min\{1,\sqrt\alpha\}$ and
$A\ge\max\{w(R),C^2/[2(\alpha-d^2)]\}$.
Since $v(r)^2\le C^2e^{-(r-R)}$ and $d<1$, we have
\[
  (-\Delta+\alpha)\bigl(Ae^{-d(r-R)}\bigr)=\left(\alpha-d^2+\frac{(N-1)d}{r}\right)
   Ae^{-d(r-R)}\ge\tfrac12v(r)^2,\quad r\ge R.
\]
The exterior maximum principle applied to the second
equation yields
$w(r)\le Ae^{-d(r-R)}$ for $r\ge R$.
Increasing the constants to cover $0\le r\le R$, we obtain
$|v(x)|+|w(x)|\le C_0e^{-c|x|}$
for some $0<c<\min\{1/2,d\}$ and every $x\in\R^N$.

\medskip
\noindent\textbf{Step 4. Exponential decay of all derivatives.}
Fix $p>N$ with $p\ge2$, and retain the exponent $c$
from Step~3. We prove by induction on $j\ge0$ that
\eqref{eq:solution-decay} holds with this exponent.
The case $j=0$ has already been established.

Suppose the estimate holds for all derivatives of order
at most $j$. For any $y\in\R^N$, it follows that
\[
 \sum_{|\beta|\le j}
 \bigl(\|\partial^\beta v\|_{L^\infty(B_1(y))}
       +\|\partial^\beta w\|_{L^\infty(B_1(y))}\bigr)
 \le C_j'e^{-c|y|}.
\]
By the product rule, the same bound holds for the
$W^{j,p}(B_1(y))$ norms of $vw$ and $v^2/2$.
Interior elliptic estimates for the two equations give
\[
\|v\|_{W^{j+2,p}(B_{1/2}(y))}
  +\|w\|_{W^{j+2,p}(B_{1/2}(y))}\le C_{j+1}'e^{-c|y|}.
\]
Since $p>N$, Sobolev embedding on $B_{1/2}(y)$ gives
\[
 \sum_{|\beta|\le j+1}
 \bigl(|\partial^\beta v(y)|+
       |\partial^\beta w(y)|\bigr)
 \le C_{j+1}e^{-c|y|}.
\]
The constants are independent of $y$, so the induction
is complete. A translation of the common center changes
only the constants $C_j$, and \eqref{eq:solution-decay}
follows in the original coordinates.

\medskip
\noindent\textbf{Step 5. Existence of a positive ground state.}
By \cite[Theorem~1.1]{ZZS}, system~\eqref{eq:system}
admits a positive ground state in $H^1(\R^N)^2$
for every $\alpha>0$ and $1\le N\le5$.
\end{proof}

We next reduce the linearized quadratic form to a scalar form
by eliminating the second component. For a positive finite-energy
solution $U=(v,w)$, recall that
$\cR_\alpha=(-\Delta+\alpha)^{-1}$ and $\cS_{\alpha,U}=-\Delta+1-w-v\cR_\alpha(v\,\cdot)$.
Let $\mathfrak q_{\alpha,U}$ and $\mathfrak s_{\alpha,U}$
denote the quadratic forms associated with $\cL_{\alpha,U}$
and $\cS_{\alpha,U}$, respectively, given by
\[
 \mathfrak q_{\alpha,U}[(\phi,\psi)]
 =\int_{\R^N}
 \bigl(
 |\nabla\phi|^2+(1-w)\phi^2
 +|\nabla\psi|^2+\alpha\psi^2
 -2v\phi\psi
 \bigr)\dd x,
\]
and
\[
 \mathfrak s_{\alpha,U}[\phi]
 =\int_{\R^N}
 \bigl(|\nabla\phi|^2+(1-w)\phi^2\bigr)\dd x
 -\langle v\phi,\cR_\alpha(v\phi)\rangle.
\]
Their form domains are $H^1(\R^N)^2$ and $H^1(\R^N)$,
respectively.

For $N\ge2$, we use the spherical-harmonic sectors, with the
sector of degree zero corresponding to radial functions.
For $N=1$, we use the even and odd subspaces instead.

The following proposition relates the Morse index and kernel
of $\cL_{\alpha,U}$ to those of $\cS_{\alpha,U}$.

\begin{proposition}\label{prop:schur}
Let $U=(v,w)$ be a positive finite-energy solution of
\eqref{eq:system}. Then, for every
$(\phi,\psi)\in H^1(\R^N)^2$,
\begin{equation}\label{eq:square}
 \mathfrak q_{\alpha,U}[(\phi,\psi)]
 =\mathfrak s_{\alpha,U}[\phi]+\|\nabla(\psi-\cR_\alpha(v\phi))\|_2^2
 +\alpha\|\psi-\cR_\alpha(v\phi)\|_2^2.
\end{equation}
Consequently,
\[
 \ker\cL_{\alpha,U}
 =\left\{
 (\phi,\cR_\alpha(v\phi)):
 \phi\in\ker\cS_{\alpha,U}
 \right\},
 \qquad
 \ind\cL_{\alpha,U}=\ind\cS_{\alpha,U}.
\]
If $U$ is centered, the same identities hold in each angular
sector for $N\ge2$, and in the even and odd subspaces for $N=1$.
\end{proposition}

\begin{proof}
\noindent\textbf{Step 1. Self-adjointness and essential spectra.}
By Lemma~\ref{lem:elliptic}, the functions $v,w$ are bounded,
real-valued, and tend to zero at infinity. Hence
\[
 \cL_{\alpha,U}
 =
 \begin{pmatrix}
 -\Delta+1&0\\
 0&-\Delta+\alpha
 \end{pmatrix}
 +
 \begin{pmatrix}
 -w&-v\\
 -v&0
 \end{pmatrix}
\]
is self-adjoint on $H^2(\R^N)^2$, since the second matrix
defines a bounded self-adjoint multiplication operator. The resolvent $\cR_\alpha$ is bounded, self-adjoint, and
positive on $L^2(\R^N)$, with
\[
 \|\cR_\alpha f\|_2\le\alpha^{-1}\|f\|_2,
 \qquad
 \|\cR_\alpha f\|_{H^2}\le C_{\alpha,N}\|f\|_2.
\]
Writing $M_af=af$ for $a=v,w$, we have
$\cS_{\alpha,U} =-\Delta+1-M_w-M_v\cR_\alpha M_v$.
Since $M_v\cR_\alpha M_v$ is bounded and self-adjoint,
$\cS_{\alpha,U}$ is self-adjoint on $H^2(\R^N)$.
The corresponding quadratic forms are well defined
on $H^1(\R^N)^2$ and $H^1(\R^N)$.

We next determine the essential spectra. By
Lemma~\ref{lem:elliptic}, $v,w\in L^\infty(\R^N)$ and
$v(x),w(x)\to0$ as $|x|\to\infty$. For $a=v,w$,
the Rellich embedding gives the compactness of
$M_a:H^2(B_R)\to L^2(B_R)$, while
\[
 \|af\|_{L^2(\R^N\setminus B_R)}
 \le\|a\|_{L^\infty(\R^N\setminus B_R)}\|f\|_2
 =o_R(1)\|f\|_2.
\]
Thus $M_v,M_w:H^2(\R^N)\to L^2(\R^N)$ are compact.
Moreover, the factorization
\[
 L^2\xrightarrow{M_v}L^2
 \xrightarrow{\cR_\alpha}H^2
 \xrightarrow{M_v}L^2
\]
shows that $M_v\cR_\alpha M_v$ is compact on $L^2$.
By Weyl's theorem,
\[
 \sigma_{\mathrm{ess}}(\cL_{\alpha,U})
 =[\min\{1,\alpha\},\infty),\qquad
 \sigma_{\mathrm{ess}}(\cS_{\alpha,U})
 =[1,\infty).
\]
Since both operators are bounded below and their essential
spectra lie in $(0,\infty)$, each has finitely many negative
eigenvalues, counted with multiplicity. Their Morse indices
therefore equal the maximal dimensions of negative-definite
subspaces of the corresponding form domains.

\medskip
\noindent\textbf{Step 2. Completion of the square.}
Let $(\phi,\psi)\in H^1(\R^N)^2$ and set
$z=\cR_\alpha(v\phi)$. Since $v\in L^\infty$,
we have $v\phi\in L^2$ and $z\in H^2(\R^N)$.
Moreover, $ (-\Delta+\alpha)z=v\phi.$
Integration by parts gives
\[
 \begin{aligned}
 \|\nabla(\psi-z)\|_2^2
  +\alpha\|\psi-z\|_2^2=&\|\nabla\psi\|_2^2+\alpha\|\psi\|_2^2
 -2\int_{\R^N}
 \bigl(\nabla\psi\cdot\nabla z+\alpha\psi z\bigr)\dd x+\|\nabla z\|_2^2+\alpha\|z\|_2^2\\=&\|\nabla\psi\|_2^2+\alpha\|\psi\|_2^2
 -2\langle v\phi,\psi\rangle
 +\langle v\phi,\cR_\alpha(v\phi)\rangle.
 \end{aligned}
\]
Using this expansion in the definitions of the two
forms yields \eqref{eq:square}.

\medskip
\noindent\textbf{Step 3. Morse index and kernel.}
By \eqref{eq:square}, every negative-definite subspace
$F\subset H^1(\R^N)$ for $\mathfrak s_{\alpha,U}$
gives a negative-definite subspace $ \widetilde F=
 \{(\phi,\cR_\alpha(v\phi)):\phi\in F\}$
for $\mathfrak q_{\alpha,U}$, with
$\dim\widetilde F=\dim F$. Hence
$\ind\cL_{\alpha,U}\ge\ind\cS_{\alpha,U}$.

Conversely, let $E\subset H^1(\R^N)^2$ be a
negative-definite subspace for $\mathfrak q_{\alpha,U}$.
The projection $(\phi,\psi)\mapsto\phi$ is injective on
$E$, since
\[
 \mathfrak q_{\alpha,U}[(0,\psi)]
 =\|\nabla\psi\|_2^2+\alpha\|\psi\|_2^2>0,
 \qquad \psi\ne0.
\]
Moreover, \eqref{eq:square} gives $\mathfrak s_{\alpha,U}[\phi]
 \le\mathfrak q_{\alpha,U}[(\phi,\psi)]<0$
for every nonzero $(\phi,\psi)\in E$.
Thus the projection of $E$ is a negative-definite
subspace for $\mathfrak s_{\alpha,U}$ of the same
dimension, and
$\ind\cS_{\alpha,U}\ge\ind\cL_{\alpha,U}$.
Consequently, $ \ind\cL_{\alpha,U}=\ind\cS_{\alpha,U}.$

\smallskip

To identify the kernels, suppose
$(\phi,\psi)\in\ker\cL_{\alpha,U}$. The second
component of the equation gives $ (-\Delta+\alpha)\psi=v\phi$ and $\psi=\cR_\alpha(v\phi).$
Substitution into the first component yields
$\cS_{\alpha,U}\phi=0$. Conversely, if
$\phi\in\ker\cS_{\alpha,U}$, then
$\psi=\cR_\alpha(v\phi)\in H^2(\R^N)$ and
$\cL_{\alpha,U}(\phi,\psi)=0$. 

\medskip
\noindent\textbf{Step 4. Angular and parity restrictions.}
By Lemma~\ref{lem:elliptic}, both components are radially
symmetric about a common point. After translating this point
to the origin, multiplication by $v,w$ and the resolvent
$\cR_\alpha$ preserve each spherical-harmonic sector when
$N\ge2$. In particular, if $\phi$ belongs to a fixed
angular sector, then so does $\cR_\alpha(v\phi)$.
Thus \eqref{eq:square} and the arguments of Step~3 apply
within each sector, giving the corresponding kernel identity
and equality of Morse indices. When $N=1$, the centered components $v,w$ are even, and
$\cR_\alpha$ commutes with reflection. Hence the same
conclusions hold separately in the even and odd subspaces.
\end{proof}

The scalar form has a negative direction at every positive
solution. Indeed, the original equations give $ \cR_\alpha(v^2)=2w,\,
 (-\Delta+1-w)v=0,$
and therefore
\[
 \cS_{\alpha,U}v=-2vw,\qquad
 \mathfrak s_{\alpha,U}[v]
 =-2\int_{\R^N}v^2w\dd x<0.
\]
Consequently, $\ind\cL_{\alpha,U}
=\ind\cS_{\alpha,U}\ge1$.
Section~\ref{sec:criterion} will establish that the
radial form has no additional negative direction or zero
mode. Together with the angular estimates, this will give
Morse index one and nondegeneracy.

\section{Angular positivity and complete monotonicity}
\label{sec:angular-complete-monotonicity}

In this section, we first prove nonnegativity of the linearized quadratic form on the nonradial subspace and identify its kernel. We then establish complete monotonicity by differentiating the radial equations with respect to \(s=r^2\). The resulting equations involve the radial Laplacian in dimension \(N+2k\), which, after conjugation by \(r^k\), corresponds to the \(k\)-th angular operator for \(N\ge2\) and the associated half-line operator for \(N=1\).

For a centered positive solution, the pair $(-v',-w')$ is
strictly positive on $(0,\infty)$ and solves the first angular
linearized equation. We use this pair to determine the kernel
of the first angular operator and obtain a positive spectral
lower bound in every higher sector.

\begin{proposition}\label{prop:angular}
Let $1\le N\le5$, $\alpha>0$, and let $U=(v,w)$ be a
centered positive finite-energy solution of \eqref{eq:system}.
For $N\ge2$, set $m=N-1$ and
$\lambda_\ell=\ell(\ell+N-2)$, $\ell\ge1$.
The Friedrichs realization on
$L^2((0,\infty),r^m\dd r)^2$ of
\[
 \cL_\ell=
 \begin{pmatrix}
 -\partial_r^2-\dfrac mr\partial_r
 +\dfrac{\lambda_\ell}{r^2}+1-w&-v\\
 -v&-\partial_r^2-\dfrac mr\partial_r
 +\dfrac{\lambda_\ell}{r^2}+\alpha
 \end{pmatrix}
\]
satisfies
\[
 \cL_1\ge0,\qquad
 \ker\cL_1=\spanop\{(v',w')\},\qquad
 \inf\sigma(\cL_\ell)>0,\quad \ell\ge2.
\]
Consequently, the full linearized quadratic form is
nonnegative on the nonradial subspace, and its kernel
there is spanned by
$\{\partial_{x_j}U:1\le j\le N\}$.
For $N=1$, the quadratic form restricted to odd
functions is nonnegative, with kernel
$\spanop\{(v',w')\}$.
\end{proposition}

\begin{proof}
\noindent\textbf{Step 1. The first angular zero mode.}
Suppose $N\ge2$. For $F=(f,g)$, write
$|F|^2=f^2+g^2$ and
$\|F\|_{L^2_m}^2=\int_0^\infty|F|^2r^m\dd r$.
The form domain of $\cL_\ell$ is the closure of
$C_c^\infty((0,\infty))^2$ under the norm
\[
 \left(
 \int_0^\infty
 \left[|F'|^2+
 \left(1+\frac{\lambda_\ell}{r^2}\right)|F|^2
 \right]r^m\dd r
 \right)^{1/2}.
\]
Since $v,w\in L^\infty$, the potential terms do not
change this domain. The corresponding quadratic form is
\[
 q_\ell(F):=\int_0^\infty
 \left[
 |F'|^2+\frac{\lambda_\ell}{r^2}|F|^2
 +(1-w)f^2+\alpha g^2-2vfg
 \right]r^m\dd r.
\]

Set $a=-v'$ and $b=-w'$. By
Lemma~\ref{lem:elliptic}, $a,b>0$ on $(0,\infty)$.
Differentiating the radial equations gives
\[
 \begin{cases}
 -a''-\dfrac mr a'
 +\dfrac m{r^2}a+(1-w)a-vb=0,\\
 -b''-\dfrac mr b'
 +\dfrac m{r^2}b+\alpha b-va=0.
 \end{cases}
\]
Since $\lambda_1=m$, this is
$\cL_1(a,b)=0$. Smooth radial symmetry gives
$a(r),b(r)=O(r)$ as $r\downarrow0$, while
\eqref{eq:solution-decay} gives exponential decay
of $a,b$ and their derivatives. Hence $(a,b)$ belongs
to the form domain. The equations hold weakly on this
domain, so $(a,b)$ belongs to $\ker\cL_1$.

\medskip
\noindent\textbf{Step 2. Nonnegativity and kernel of the first sector.}
For $\xi,\zeta\in C_c^\infty((0,\infty))$, testing the
equations for $a,b$ by $a\xi^2,b\zeta^2$, respectively,
and integrating by parts gives
\[
\int_0^\infty
 \left[|(a\xi)'|^2+
 \left(\frac m{r^2}+1-w\right)a^2\xi^2
 \right]r^m\dd r=
 \int_0^\infty
 \left[a^2|\xi'|^2+vab\xi^2\right]r^m\dd r,
\]
and
\[
\int_0^\infty
 \left[|(b\zeta)'|^2+
 \left(\frac m{r^2}+\alpha\right)b^2\zeta^2
 \right]r^m\dd r=
 \int_0^\infty
 \left[b^2|\zeta'|^2+vab\zeta^2\right]r^m\dd r.
\]
Subtracting the coupling term
$2\int_0^\infty vab\xi\zeta r^m\dd r$, we obtain
\begin{equation}\label{eq:angular-ground-transform}
 q_1(a\xi,b\zeta)
 =\int_0^\infty
 \left[
 a^2|\xi'|^2+b^2|\zeta'|^2
 +vab|\xi-\zeta|^2
 \right]r^m\dd r.
\end{equation}
Since $a,b>0$, every compactly supported smooth pair
away from zero has this form. By density,
$q_1\ge0$ on its full form domain, and hence $\cL_1\ge0$.

Let $F=(f,g)\in\ker\cL_1$. For a smooth compactly
supported cutoff $\chi$, testing $\cL_1F=0$ by
$\chi^2F$ gives
$q_1(\chi F) =\int_0^\infty|\chi'|^2|F|^2r^m\dd r$.
Choose $\chi=\chi_{\varepsilon,R}$ equal to one on
$[2\varepsilon,R]$, zero outside $[\varepsilon,2R]$,
and satisfying $|\chi'|\le C/\varepsilon$ near zero
and $|\chi'|\le C/R$ near infinity. Then
\[
 0\le q_1(\chi_{\varepsilon,R}F)\le C\int_\varepsilon^{2\varepsilon}
 |F|^2r^{m-2}\dd r+\frac C{R^2}
 \int_R^{2R}|F|^2r^m\dd r
 \longrightarrow0
\]
as $\varepsilon\downarrow0$ and $R\to\infty$.
Indeed, $\lambda_1=m>0$ and membership in the
form domain give
$\int_0^\infty|F|^2r^{m-2}\dd r<\infty$,
while $\|F\|_{L^2_m}<\infty$ controls the second term.

On any compact interval $J\Subset(0,\infty)$,
identity \eqref{eq:angular-ground-transform}
therefore yields
\[
 \int_J
 \left[
 a^2\left|\left(\frac fa\right)'\right|^2
 +b^2\left|\left(\frac gb\right)'\right|^2
 +vab\left|\frac fa-\frac gb\right|^2
 \right]r^m\dd r=0.
\]
Since $a,b,v>0$, we obtain
$(f/a)'=(g/b)'=0$ and $f/a=g/b$ on $(0,\infty)$.
Thus $F=c(a,b)$ for some $c\in\R$, proving $\ker\cL_1=\spanop\{(v',w')\}.$

\medskip
\noindent\textbf{Step 3. Positivity of higher angular sectors.}
For $\ell\ge2$, set
$d_\ell=\lambda_\ell-\lambda_1>0$.
The form domains of $\cL_\ell$ and $\cL_1$
coincide, and
$q_\ell(F)=q_1(F) +d_\ell\int_0^\infty|F|^2r^{m-2}\dd r$.
Since $q_1\ge0$, $ q_\ell(F)\ge
 d_\ell\int_0^\infty|F|^2r^{m-2}\dd r.$
Let $\mu_0=\min\{1,\alpha\}$ and choose $R_0>0$
such that $v(r)+w(r)\le\mu_0/2$ for $r\ge R_0$.
Set $C_0=\|v+w\|_\infty$.
Using $2v|fg|\le v|F|^2$, we obtain
\[
 \begin{aligned}
 q_\ell(F)
 &\ge\mu_0\|F\|_{L^2_m}^2
 -\int_0^\infty(v+w)|F|^2r^m\dd r\\
 &\ge\frac{\mu_0}{2}\|F\|_{L^2_m}^2
 -C_0\int_0^{R_0}|F|^2r^m\dd r\ge\frac{\mu_0}{2}\|F\|_{L^2_m}^2
 -\frac{C_0R_0^2}{d_\ell}q_\ell(F).
 \end{aligned}
\]
Consequently,
\[
 q_\ell(F)\ge
 \frac{\mu_0}{2(1+C_0R_0^2/d_\ell)}
 \|F\|_{L^2_m}^2.
\]
Since $d_\ell\ge d_2=N+1$, this gives
\[
 \inf\sigma(\cL_\ell)\ge
 \frac{\mu_0}{2(1+C_0R_0^2/(N+1))}>0,
 \qquad\ell\ge2.
\]
The spherical-harmonic decomposition now shows that
the full quadratic form is nonnegative on the
nonradial subspace. Its kernel is contained in the
first angular sector and, by Step~2, is generated
by the $N$ translation derivatives
$\partial_{x_j}U$, $1\le j\le N$.

\medskip
\noindent\textbf{Step 4. The one-dimensional odd sector.}
Suppose $N=1$. Since $v,w$ are even, the linearized
operator preserves the odd subspace. Restriction to
$(0,\infty)$ gives the Dirichlet operator
\[
 \cL_{\mathrm{odd}}=
 \begin{pmatrix}
 -\partial_r^2+1-w&-v\\
 -v&-\partial_r^2+\alpha
 \end{pmatrix}
\]
with form domain $H_0^1((0,\infty))^2$.
The pair $(a,b)=(-v',-w')$ is strictly positive
on $(0,\infty)$, vanishes at zero, and solves
$\cL_{\mathrm{odd}}(a,b)=0$.

Testing these equations as in Step~2 gives
\eqref{eq:angular-ground-transform} with $m=0$.
Hence the odd quadratic form is nonnegative.
To identify its kernel, let
$F\in\ker\cL_{\mathrm{odd}}$ and use the cutoffs
$\chi_{\varepsilon,R}$ from Step~2.
The Hardy inequality
\[
 \int_0^\infty\frac{|f|^2}{r^2}\dd r
 \le4\int_0^\infty|f'|^2\dd r,
 \qquad f\in H_0^1((0,\infty)),
\]
controls the cutoff error near zero. Indeed, for
$f\in C_c^\infty((0,\infty))$, integration by parts
and Cauchy--Schwarz inequality give
\[
 \int_0^\infty\frac{f^2}{r^2}\dd r=2\int_0^\infty\frac{ff'}r\dd r\le2
 \left(\int_0^\infty\frac{f^2}{r^2}\dd r\right)^{1/2}
 \|f'\|_2,
\]
and the inequality extends to $H_0^1$ by density.
Therefore,
\[
 \begin{aligned}
 0\le q_{\mathrm{odd}}(\chi_{\varepsilon,R}F)
 &\le C\int_\varepsilon^{2\varepsilon}
 \frac{|F|^2}{r^2}\dd r+\frac C{R^2}\int_R^{2R}|F|^2\dd r
 \longrightarrow0.
 \end{aligned}
\]
Applying the ground-state identity on every compact
subinterval of $(0,\infty)$ gives
$F=c(a,b)$ for some $c\in\R$. Thus, $ \ker\cL_{\mathrm{odd}}
 =\spanop\{(v',w')\},$
which completes the proof.
\end{proof}

The angular estimates also determine the signs of all derivatives
with respect to the squared radius $s=r^2$. The resulting linear
equations in dimensions $N+2k$ yield complete monotonicity.
Bernstein's theorem then provides the Gaussian integral
representation used in the next section.

\begin{lemma}
\label{lem:complete-monotonicity}
Let $1\le N\le5$, $\alpha>0$, and let $(v,w)$ be a
centered positive finite-energy solution of \eqref{eq:system}.
Set $u=v/\sqrt2$ and
\[
 \mathsf u(s)=u(\sqrt s),\qquad
 \mathsf w(s)=w(\sqrt s),\qquad s\ge0.
\]
Then $\mathsf u,\mathsf w\in C^\infty([0,\infty))$ and,
for every integer $k\ge0$,
\begin{equation}\label{eq:complete-monotonicity}
 (-1)^k\mathsf u^{(k)}(s)>0,\qquad
 (-1)^k\mathsf w^{(k)}(s)>0,
 \qquad s>0.
\end{equation}
\end{lemma}

\begin{proof}
\noindent\textbf{Step 1. Differentiation in the squared radius.}
By Lemma~\ref{lem:elliptic}, $u,w$ are smooth radial
functions whose derivatives decay exponentially.
Their restrictions to a line through the origin are
smooth and even. To verify smoothness in $s=r^2$,
let $h$ be either restriction and define recursively
\[
 h_0=h,\qquad
 h_{j+1}(r)=\frac{h_j'(r)}{2r}
 =\frac12\int_0^1 h_j''(tr)\dd t,\qquad r>0.
\]
Since each $h_j$ extends to a smooth even function,
the recursion shows that $h_{j+1}$ does as well.
Moreover,
$h_j(r)=\frac{\mathrm d^j}{\mathrm ds^j}
h(\sqrt s)|_{s=r^2}$ for $r>0$.
Hence $\mathsf u,\mathsf w\in C^\infty([0,\infty))$.

For each integer $k\ge0$, set
\[
 u_k(r)=(-1)^k\mathsf u^{(k)}(r^2),\qquad
 w_k(r)=(-1)^k\mathsf w^{(k)}(r^2),\qquad
 D_k=N+2k.
\]
These functions are smooth and even in $r$, with
$u_k'(r),w_k'(r)=O(r)$ as $r\downarrow0$.
For $r\ge1$, differentiation using
$\partial_s=(2r)^{-1}\partial_r$ shows that
$u_k,w_k$ and their first two radial derivatives
decay exponentially. Regarding them
as radial functions on $\R^{D_k}$, we have
$u_k,w_k\in H^2_{\mathrm{rad}}(\R^{D_k})$.

For $D\ge1$, write
$L_D=-\partial_r^2-(D-1)r^{-1}\partial_r$.
In terms of $s=r^2$, the equations become
\[
 \begin{cases}
 -4s\mathsf u''-2N\mathsf u'+\mathsf u
   =\mathsf u\mathsf w,\\
 -4s\mathsf w''-2N\mathsf w'+\alpha\mathsf w
   =\mathsf u^2.
 \end{cases}
\]
For any smooth function $H$,
\[
 \frac{\mathrm d^k}{\mathrm ds^k}
 (4sH''+2NH')
 =4sH^{(k+2)}+2(N+2k)H^{(k+1)}.
\]
Thus, by Leibniz' rule, for every $k\ge1$,
\begin{equation}\label{eq:complete-monotonicity-shift}
 (L_{D_k}+1-w)u_k-uw_k=\sum_{j=1}^{k-1}\binom{k}{j}u_jw_{k-j},\quad
 (L_{D_k}+\alpha)w_k-2uu_k=\sum_{j=1}^{k-1}\binom{k}{j}u_ju_{k-j}.
\end{equation}

\medskip
\noindent\textbf{Step 2. Conjugation and operator domains.}
For $k\ge2$, define $T_kf=r^kf$. Since $D_k=N+2k$,
\[
 \int_0^\infty|T_kf|^2r^{N-1}\dd r
 =\int_0^\infty|f|^2r^{D_k-1}\dd r.
\]
Thus $T_k$ is unitary between the corresponding weighted
$L^2$ spaces. Writing $\lambda_k=k(k+N-2)$, we have,
for $f\in C_c^\infty((0,\infty))$,
\[
 \left(L_N+\frac{\lambda_k}{r^2}\right)T_kf
 =T_kL_{D_k}f
\]
and
\[
 \int_0^\infty
 \left(|(T_kf)'|^2+
 \frac{\lambda_k}{r^2}|T_kf|^2\right)r^{N-1}\dd r
 =\int_0^\infty|f'|^2r^{D_k-1}\dd r.
\]
Since $D_k>2$, smooth radial functions can be
approximated in $H^1(\R^{D_k})$ by functions supported
away from the origin. Indeed, for a bounded smooth
radial function, a cutoff near zero has squared
$H^1$ error $O(\varepsilon^{D_k-2})$.
Thus the quadratic-form identity extends to the
corresponding closed form domains.

Set $X_k=(\sqrt2u_k,w_k)$ and define
\[
 \mathscr L_k=
 \begin{pmatrix}
 L_{D_k}+1-w&-v\\
 -v&L_{D_k}+\alpha
 \end{pmatrix}
\]
on the radial subspace of $L^2(\R^{D_k})^2$.
Since $v,w\in L^\infty$, this operator is a bounded
self-adjoint perturbation of the radial Laplacian,
with $D(\mathscr L_k)=H^2_{\mathrm{rad}}(\R^{D_k})^2.$
The closed-form identity shows that
$T_k\mathscr L_kT_k^{-1}$ is the Friedrichs
realization of $\cL_k$ when $N\ge2$, and of
$\cL_{\mathrm{odd}}+\frac{k(k-1)}{r^2}I$
when $N=1$. By Step~1, $X_k\in D(\mathscr L_k)$.
Consequently, $T_kX_k$ belongs to the corresponding
Friedrichs operator domain.

\medskip
\noindent\textbf{Step 3. Positivity of the shifted operators.}
For $N\ge2$, Proposition~\ref{prop:angular} gives
$\inf\sigma(\cL_k)>0$ for every $k\ge2$.
By the unitary equivalence in Step~2,
$\mathscr L_k\ge c_kI$ for some $c_k>0$.

For $N=1$, the quadratic form of
$\cL_{\mathrm{odd}}+k(k-1)r^{-2}I$ is
\[
 q_k(F)=q_{\mathrm{odd}}(F)
 +k(k-1)\int_0^\infty\frac{|F|^2}{r^2}\dd r.
\]
Its form domain is $H_0^1((0,\infty))^2$, by the
Hardy inequality. Since $q_{\mathrm{odd}}\ge0$
by Proposition~\ref{prop:angular},
$q_k(F)\ge k(k-1) \int_0^\infty\frac{|F|^2}{r^2}\dd r$.
Let $\mu_0=\min\{1,\alpha\}$ and choose $R_0>0$
such that $v+w\le\mu_0/2$ on $[R_0,\infty)$.
With $C_0=\|v+w\|_\infty$, the inequality
$2v|fg|\le v|F|^2$ gives
\[
 q_k(F)\ge\frac{\mu_0}{2}\|F\|_2^2
 -C_0\int_0^{R_0}|F|^2\dd r\ge\frac{\mu_0}{2}\|F\|_2^2
 -\frac{C_0R_0^2}{k(k-1)}q_k(F).
\]
Consequently,
\[
 q_k(F)\ge
 \frac{\mu_0}
 {2(1+C_0R_0^2/[k(k-1)])}\|F\|_2^2.
\]
Thus $\mathscr L_k\ge c_kI$ also when $N=1$.

We next show that $\mathscr L_k^{-1}$ preserves
nonnegativity. Let $F\ge0$ componentwise and
$X=\mathscr L_k^{-1}F$. Write $X=X^+-X^-$,
where the positive and negative parts are taken
componentwise. Both belong to the form domain.
Since the off-diagonal coefficients are $-v<0$,
\[
 \mathfrak q_k(X^+,X^-)
 =-|\mathbb S^{D_k-1}|\int_0^\infty
 v(X_1^+X_2^-+X_2^+X_1^-)
 r^{D_k-1}\dd r\le0,
\]
where $\mathfrak q_k$ is the bilinear form of
$\mathscr L_k$. Testing $\mathscr L_kX=F$ by $X^-$
therefore gives
\[
 0\le\langle F,X^-\rangle=\mathfrak q_k(X^+,X^-)
   -\mathfrak q_k[X^-]\le-c_k\|X^-\|_2^2.
\]
Hence $X^-=0$, so $\mathscr L_k^{-1}$ preserves nonnegativity.

\medskip
\noindent\textbf{Step 4. Induction and strict positivity.}
The assertion holds for $k=0$ since $u,w>0$.
For $k=1$, strict radial decrease gives
$u_1(r)=-\frac{u'(r)}{2r}>0$ and $w_1(r)=-\frac{w'(r)}{2r}>0$ for $r>0$.

Fix $k\ge2$ and suppose that $u_j,w_j>0$ on
$(0,\infty)$ for every $0\le j<k$. Multiplying
the first equation of
\eqref{eq:complete-monotonicity-shift} by $\sqrt2$,
we obtain $ \mathscr L_kX_k=F_k,$
where
\[
 F_k=
 \begin{pmatrix}
 \displaystyle\sqrt2\sum_{j=1}^{k-1}
 \binom{k}{j}u_jw_{k-j}\\[2mm]
 \displaystyle\sum_{j=1}^{k-1}
 \binom{k}{j}u_ju_{k-j}
 \end{pmatrix}.
\]
By the induction hypothesis, both components
of $F_k$ are strictly positive on $(0,\infty)$.
Step~3 gives
$X_k=\mathscr L_k^{-1}F_k\ge0$.

Suppose that the first component of $X_k$ vanishes
at some $r_0>0$. Since it is nonnegative,
its first derivative vanishes and its second
derivative is nonnegative at $r_0$. The first
equation of $\mathscr L_kX_k=F_k$ then gives
$F_{k,1}(r_0) =-X_{k,1}''(r_0)-v(r_0)X_{k,2}(r_0) \le0$,
contrary to $F_{k,1}(r_0)>0$.
The same argument applied to the second equation
excludes a zero of $X_{k,2}$. Hence
$u_k(r),w_k(r)>0$ for every $r>0$. Induction on $k$ proves
\eqref{eq:complete-monotonicity}.
\end{proof}

\section{Gaussian mixtures and a strict cumulative inequality}
\label{sec:gaussian-cumulative}

By Lemma~\ref{lem:complete-monotonicity} and Bernstein's
theorem, $w$ is a positive mixture of Gaussian functions
$e^{-tr^2}$. In the present section, we establish a strict inequality relating
the integrals of $(w')^2$ and $w^2$ over $(0,r)$ and a
boundary term at $r$. Applying this inequality to the
second equation of \eqref{eq:system} yields a strict ordering
of the normalized cumulative integrals of $u^2w$, $w^2$,
and $w$, which will be used in Section~\ref{sec:criterion}.

The following lemma proves the inequality without
assuming $w$ satisfies a differential equation.

\begin{lemma}
\label{lem:gaussian-mixture}
Let $N\ge1$, and let $w:[0,\infty)\to(0,\infty)$
be continuous at zero, smooth on $(0,\infty)$, and
satisfy $w(r)\to0$ as $r\to\infty$.
Suppose that $s\mapsto w(\sqrt s)$ is completely
monotone. For $r>0$, set
\[
 D_r:=\int_0^r w^2s^{N-1}\dd s,\qquad
 B_r:=\int_0^r(w')^2s^{N-1}\dd s,
\]
and assume that $D:=D_\infty<\infty$ and
$B:=B_\infty<\infty$. Then
\[ K_r:=B_r-\frac BD D_r
 +r^{N-1}w(r)(-w'(r))>0,
 \qquad r>0.\]
\end{lemma}

\begin{proof}
\noindent\textbf{Step 1. Gaussian representation.}
By Bernstein's theorem \cite[Theorem~1.4]{SSV},
there exists a positive measure $\mu$ on $[0,\infty)$
such that
$w(r)=\int_{[0,\infty)}e^{-tr^2}\dd\mu(t)$ for $r>0$.
Continuity at zero and monotone convergence give
$\mu([0,\infty))=w(0)<\infty$. Moreover, $ \mu(\{0\})=\lim_{r\to\infty}w(r)=0.$
Thus $\mu$ is a finite nonzero positive measure on
$(0,\infty)$. For every $r>0$, differentiation under
the integral gives
$-w'(r)=2r\int_0^\infty te^{-tr^2}\dd\mu(t)$.

\medskip
\noindent\textbf{Step 2. Covariance identity.}
Set $p=N/2$, $\lambda=t+z$, and
$h(t,z)=2tz/(t+z)$. Define
\[
 I_\lambda(r)=\int_0^r s^{N-1}e^{-\lambda s^2}\dd s,\quad
 F_p(x)=\frac1{\Gamma(p)}
 \int_0^x y^{p-1}e^{-y}\dd y.
\]
The substitution $y=\lambda s^2$ gives
$I_\lambda(\infty)=\Gamma(p)/(2\lambda^p)$ and
$I_\lambda(r)=I_\lambda(\infty)F_p(\lambda r^2)$.
Integration by parts yields
\[
 \int_0^r s^{N+1}e^{-\lambda s^2}\dd s
 =\frac N{2\lambda}I_\lambda(r)
 -\frac{r^Ne^{-\lambda r^2}}{2\lambda}.
\]

Using the Gaussian representation of $w$ and
Tonelli's theorem, we obtain
\[
 D_r=\iint I_\lambda(r)\dd\mu(t)\dd\mu(z).
\]
Similarly, the preceding integration-by-parts identity gives
\[
B_r
 =N\iint hI_\lambda(r)\dd\mu(t)\dd\mu(z)-r^N\iint he^{-\lambda r^2}
 \dd\mu(t)\dd\mu(z).
\]
By symmetry in $t$ and $z$, the boundary term satisfies
\[
 r^{N-1}w(r)(-w'(r))
 =r^N\iint\lambda e^{-\lambda r^2}
 \dd\mu(t)\dd\mu(z).
\]
Taking $r\to\infty$ in the nonnegative integral
representation of $B$ gives
$B=N\iint hI_\lambda(\infty) \dd\mu(t)\dd\mu(z)$.
All integrals are finite. Indeed, $I_\lambda(r)\le
I_\lambda(\infty)$, and the corresponding integrals
are controlled by $D$ and $B$. Moreover,
$0<h\le\lambda/2$ and
$\lambda e^{-\lambda r^2}\le (er^2)^{-1}$,
so the boundary integrals are finite since $\mu$
is a finite measure.

Define the probability measure
\[
 \dd\pi(t,z)=
 \frac{I_{t+z}(\infty)}D
 \dd\mu(t)\dd\mu(z)
 =\frac{\Gamma(p)}{2D(t+z)^p}
 \dd\mu(t)\dd\mu(z).
\]
For $r>0$, let $f_r(t,z)=F_p((t+z)r^2)$.
The preceding identities give
$\mathbb E_\pi h=B/(ND)$,
$\mathbb E_\pi f_r=D_r/D$, and
$\mathbb E_\pi(hf_r) =\frac1D\iint hI_\lambda(r) \dd\mu(t)\dd\mu(z)$.
Consequently,
\begin{equation}\label{eq:gaussian-covariance-identity}
 \frac{K_r}{D}=N\operatorname{Cov}_\pi(h,f_r)+\frac{r^N}{D}\iint
 (\lambda-h)e^{-\lambda r^2}
 \dd\mu(t)\dd\mu(z),
\end{equation}
where
$\operatorname{Cov}_\pi(h,f_r)
=\mathbb E_\pi(hf_r)
-\mathbb E_\pi h\,\mathbb E_\pi f_r$.

\medskip
\noindent\textbf{Step 3. Nonnegativity of the covariance.}
For $t>0$, the conditional distribution of $z$
under $\pi$ is
\[
 \pi_t(\dd z)=
 \frac{(t+z)^{-p}\dd\mu(z)}
 {\int_0^\infty(t+y)^{-p}\dd\mu(y)}.
\]
If $t_2>t_1>0$, then
\[
 \frac{\dd\pi_{t_2}}{\dd\pi_{t_1}}(z)
 =C_{t_1,t_2}
 \left(\frac{t_1+z}{t_2+z}\right)^p
\]
is nondecreasing in $z$. For any probability measure
$\nu$ and bounded nondecreasing functions $a,b$,
\[
 \operatorname{Cov}_\nu(a,b)
 =\frac12\iint
 (a(x)-a(y))(b(x)-b(y))
 \dd\nu(x)\dd\nu(y)\ge0.
\]
Applying this to the density ratio gives
$\mathbb E_{\pi_{t_2}}\varphi\ge\mathbb E_{\pi_{t_1}}\varphi$
for every bounded nondecreasing $\varphi$.

For $L>0$, set $h_L=\min\{h,L\}$.
Both $h_L(t,z)$ and $f_r(t,z)$ are bounded and
nondecreasing in each variable. Hence $ \operatorname{Cov}_{\pi_t}
 (h_L(t,\cdot),f_r(t,\cdot))\ge0.$
The preceding comparison also shows that
\[
 t\longmapsto
 \mathbb E_{\pi_t}h_L(t,\cdot),
 \qquad
 t\longmapsto
 \mathbb E_{\pi_t}f_r(t,\cdot)
\]
are nondecreasing. Let $\bar\pi$ be the first
marginal of $\pi$. The law of total covariance
therefore gives
\[
 \begin{aligned}
 \operatorname{Cov}_\pi(h_L,f_r)=\mathbb E_{\bar\pi}
   \left[\operatorname{Cov}_{\pi_t}
   (h_L(t,\cdot),f_r(t,\cdot))\right]+\operatorname{Cov}_{\bar\pi}
 \left(\mathbb E_{\pi_t}h_L,
       \mathbb E_{\pi_t}f_r\right)
 \ge0.
 \end{aligned}
\]
Since $h\in L^1(\pi)$ and $0\le f_r\le1$,
dominated convergence as $L\to\infty$ yields $ \operatorname{Cov}_\pi(h,f_r)\ge0.$

\medskip
\noindent\textbf{Step 4. Strict positivity.}
For $t,z>0$,
$\lambda-h =t+z-\frac{2tz}{t+z} =\frac{t^2+z^2}{t+z}>0$.
Since $\mu$ is nonzero, the second term in
\eqref{eq:gaussian-covariance-identity} is strictly
positive for every $r>0$. Together with the
nonnegative covariance from Step~3, we complete the proof.
\end{proof}

We apply Lemma~\ref{lem:gaussian-mixture} to the second
equation of \eqref{eq:system}. This gives a strict ordering
of the normalized cumulative integrals of $u^2w$, $w^2$,
and $w$, and a cumulative sign used in
Section~\ref{sec:criterion}.

\begin{proposition}
\label{prop:all-parameter-source}
Let $1\le N\le5$, $\alpha>0$, and let $(v,w)$ be a
centered positive finite-energy solution of \eqref{eq:system}.
Set $u=v/\sqrt2$ and define
\[
 J_r=\int_0^r ws^{N-1}\dd s,\quad
 D_r=\int_0^r w^2s^{N-1}\dd s,\quad
 C_r=\int_0^r u^2ws^{N-1}\dd s.
\]
Write $J=J_\infty$, $D=D_\infty$, $C=C_\infty$,
and set $c=\alpha(J+D)/C$. Then
\begin{equation}\label{eq:gaussian-source-concentration}
 \frac{C_r}{C}>\frac{D_r}{D}>\frac{J_r}{J},
 \qquad r>0.
\end{equation}
Moreover, the function
\[ H(r):=\int_0^r
 [2\alpha(w+w^2)-cv^2w]s^{N-1}\dd s
 =2\alpha(J_r+D_r)-2cC_r\]
satisfies $H(r)<0$ for every $r>0$, with
$H(0)=H(\infty)=0$.
\end{proposition}

\begin{proof}
\noindent\textbf{Step 1. Integral identities.}
By Lemmas~\ref{lem:elliptic} and
\ref{lem:complete-monotonicity}, $w$ satisfies the
hypotheses of Lemma~\ref{lem:gaussian-mixture}.
All integrals defining $J,D,C$ are finite and
strictly positive.

Let $B_r,B$, and $K_r$ be as in
Lemma~\ref{lem:gaussian-mixture}. Multiplying
$-w''-\frac{N-1}{r}w'+\alpha w=u^2$
by $wr^{N-1}$ and integrating over $(0,r)$ gives
$C_r=B_r+\alpha D_r+r^{N-1}w(r)(-w'(r))$.
Since $w'(r)=O(r)$ as $r\downarrow0$ and $w,w'$
decay exponentially at infinity, the boundary
terms vanish at the corresponding endpoints.
Letting $r\to\infty$, we obtain $ C=B+\alpha D.$

\medskip
\noindent\textbf{Step 2. Strict cumulative ordering.}
The preceding identities give
\[
 \frac{C_r}{C}-\frac{D_r}{D}=\frac1C\left(
 B_r-\frac BD D_r
 +r^{N-1}w(r)(-w'(r))\right)=\frac{K_r}{C}>0,
\]
where the strict inequality follows from
Lemma~\ref{lem:gaussian-mixture}. Since $w$ is strictly decreasing, we also have
\[
D_rJ-J_rD
 =\int_0^r\int_r^\infty
 w(s)w(t)[w(s)-w(t)]\cdot s^{N-1}t^{N-1}\dd t\dd s>0.
\]
Dividing by $DJ>0$ yields $D_r/D>J_r/J$.
This proves \eqref{eq:gaussian-source-concentration}.

\medskip
\noindent\textbf{Step 3. The cumulative source sign.}
By the definition of $c$ and the identities in
Step~2,
\[
 \frac{H(r)}2=\alpha(J_r+D_r)
   -\frac{\alpha(J+D)}{C}C_r=-\alpha\left[
 \frac{J+D}{C}K_r
 +J\left(\frac{D_r}{D}-\frac{J_r}{J}\right)
 \right]<0
\]
for every $r>0$. Clearly $H(0)=0$, while
$H(\infty)=2\alpha(J+D)-2cC=0$.

\end{proof}

\section{Radial Green kernels and coercivity}
\label{sec:criterion}

Proposition~\ref{prop:all-parameter-source} gives
$H(r)<0$ for every $r>0$. We first transfer this
inequality to $\Gamma(r)<0$ through the radial Green
kernel. We then establish the existence of a Rayleigh
maximizer $h=v\eta$ with $\eta$ nondecreasing.
Pairing its generalized eigenvalue equation with the
dilation derivative yields $\tau<1$. This gives
coercivity of the reduced linearization on $T_U$,
radial Morse index one, and trivial radial kernel.
The arguments apply to every centered positive
finite-energy solution, without a minimizing assumption.

Fix such a solution $U=(v,w)$. Recall that
\[
 \cS_{\alpha,U}
 =-\Delta+1-w-\mathcal B_{\alpha,U},
 \qquad
 \mathcal B_{\alpha,U}h
 :=v\cR_\alpha(vh).
\]
We work with real-valued functions. The quadratic
form of $\cS_{\alpha,U}$ has domain $H^1(\R^N)$,
and $\mathcal B_{\alpha,U}$ is bounded and
self-adjoint on $L^2(\R^N)$.

Set $m=N-1$, $\sigma_N=|\mathbb S^{N-1}|$
(with $\sigma_1=2$), and define
$n(r)=r^mv(r)^2w(r)$ and $\dd\nu(r)=\sigma_Nn(r)\dd r$.
For $h=v\eta$, the constraint defining $T_U$ becomes
$\int_0^\infty\eta\dd\nu=0$.
The measure $\nu$ is finite and has a strictly
positive density on $(0,\infty)$. Unless specified
otherwise, radial integrals are taken over $(0,\infty)$.

\subsection{The radial resolvent and cumulative integrals}

The positive convolution kernel of $\cR_\alpha$ is
\[
 G_\alpha(x)=\int_0^\infty e^{-\alpha t}
 (4\pi t)^{-N/2}e^{-|x|^2/(4t)}\dd t,
 \qquad x\ne0.
\]
We also write $G_\alpha(r)$ for its radial profile, where $r=|x|$.
By Tonelli's theorem,
$\int_{\R^N}G_\alpha\dd x=1/\alpha$.
Thus $\cR_\alpha$ extends to a bounded positive
operator on $L^\infty(\R^N)$, with
$\cR_\alpha1=1/\alpha$. For nonnegative measurable
$f$, the same convolution formula defines
$\cR_\alpha f$ wherever the integral is finite.

Let $a,b>0$ satisfy
\[
 -a''-\frac mr a'+\alpha a=0,
 \qquad
 -b''-\frac mr b'+\alpha b=0
 \quad\text{on }(0,\infty),
\]
where $a$ is regular at zero with $a'(0)=0$,
$b$ decays at infinity, and
$r^m(a'b-ab')=1$.
Such functions exist by the explicit construction
in the proof below. Set
$k(r,s)=a(\min\{r,s\})b(\max\{r,s\})$
and define
\[
 (P\eta)(r)=\frac{\cR_\alpha(v^2\eta)(r)}{2w(r)},
 \qquad
 e_t(r)=\mathbf1_{(t,\infty)}(r)
 -\frac{\nu((t,\infty))}{\nu((0,\infty))}
\]
for $t>0$. The following lemma establishes the radial
Green representation and the monotonicity properties of $P$.

\begin{lemma}\label{lem:criterion-green}
For every radial $f\in L^2(\R^N)$, the resolvent satisfies
\begin{equation}\label{eq:criterion-green-formula}
 (\cR_\alpha f)(r)
 =\int_0^\infty k(r,s)f(s)s^m\dd s
\end{equation}
for almost every $r>0$. The formula also holds for
nonnegative measurable $f$ wherever the integral is finite.

Moreover, $P1=1$, $P$ is reversible with respect to
$\nu$, and $P$ preserves bounded nondecreasing functions.
For every $t>0$, $Pe_t$ is strictly increasing, and
\[
 \langle ve_s,\mathcal B_{\alpha,U}(ve_t)
 \rangle_{L^2(\R^N)}>0,
 \qquad s,t>0.
\]
The pairing is well defined on $L^2$, without requiring
$ve_s,ve_t\in H^1(\R^N)$.
\end{lemma}

\begin{proof}
\noindent\textbf{Step 1. Radial Green representation.}
For $N\ge2$, put $\beta=(N-2)/2$ and choose
$a(r)=r^{-\beta}I_\beta(\sqrt\alpha r)$ and $b(r)=r^{-\beta}K_\beta(\sqrt\alpha r)$,
where $I_\beta,K_\beta$ are the modified Bessel
functions. Their endpoint asymptotics and Wronskian
identity give the stated conditions; see
\cite[Equations~(10.25.1)--(10.25.3)
and (10.28.2) together with Section~10.30]{DLMF}.
For $N=1$, take
$a(r)=\cosh(\sqrt\alpha r)$ and $b(r)=\alpha^{-1/2}e^{-\sqrt\alpha r}$.
In both cases, $k$ is continuous across $r=s$,
satisfies the regular and decaying endpoint conditions,
and has the derivative jump
$\partial_rk(s+,s)-\partial_rk(s-,s)=-s^{-m}$.
Consequently,
$\left(-\partial_r^2-\frac mr\partial_r+\alpha\right) k(r,s)=s^{-m}\delta_s(r)$
in the distributional sense. This proves
\eqref{eq:criterion-green-formula} for smooth compactly
supported radial sources. Positivity and approximation
extend the formula to bounded or nonnegative sources
whenever the corresponding integrals are finite.
For a signed radial $f\in L^2(\R^N)$, apply the formula
to $f^+$ and $f^-$. The boundedness of $\cR_\alpha$ on
$L^2$ makes both integrals finite almost everywhere.
Subtracting gives \eqref{eq:criterion-green-formula}.

\medskip
\noindent\textbf{Step 2. Monotonicity of the normalized resolvent.}
The Wronskian identity gives
$\left(\frac ab\right)'(r) =\frac1{r^mb(r)^2}>0$.
For $0<r_1<r_2$, the ratio
$k(r_2,s)/k(r_1,s)$ is constant on $(0,r_1)$,
strictly increasing on $(r_1,r_2)$, and constant
on $(r_2,\infty)$. Hence it is nondecreasing in $s$.

Since $\cR_\alpha(v^2)=2w$, the measure
$\dd\kappa_r(s)= \frac{k(r,s)v(s)^2s^m}{2w(r)}\dd s$
is a probability measure, and
$(P\eta)(r)=\int_0^\infty\eta(s)\dd\kappa_r(s)$.
For $r_2>r_1$, the density ratio
\[
 \rho(s)=\frac{\dd\kappa_{r_2}}{\dd\kappa_{r_1}}(s)
 =\frac{w(r_1)}{w(r_2)}
  \frac{k(r_2,s)}{k(r_1,s)}
\]
is nondecreasing. If $\eta$ is bounded and
nondecreasing, the covariance identity gives
\[
 \begin{aligned}
 P\eta(r_2)-P\eta(r_1)
 &=\operatorname{Cov}_{\kappa_{r_1}}(\eta,\rho)\\
 &=\frac12\iint
 [\eta(s)-\eta(t)][\rho(s)-\rho(t)]
 \dd\kappa_{r_1}(s)\dd\kappa_{r_1}(t)
 \ge0.
 \end{aligned}
\]
Thus $P$ preserves bounded nondecreasing functions.

\medskip
\noindent\textbf{Step 3. Strict increase of centered indicators.}
Define
\[
 \mathcal I(r)=\int_0^r a(s)v(s)^2s^m\dd s,
 \qquad
 \mathcal J(r)=\int_r^\infty b(s)v(s)^2s^m\dd s.
\]
Both functions are strictly positive on $(0,\infty)$.
The Green formula and $\cR_\alpha(v^2)=2w$ give
$2w(r)=b(r)\mathcal I(r)+a(r)\mathcal J(r)$.
Since $\mathcal I'=av^2r^m$ and
$\mathcal J'=-bv^2r^m$, differentiation yields
$2w'(r)=b'(r)\mathcal I(r)+a'(r)\mathcal J(r)$.

For fixed $t>0$, let
$\phi_t(r)=P\mathbf1_{(0,t)}(r)$.
The Green formula gives
\[
 \phi_t(r)=
 \begin{cases}
  1-\dfrac{a(r)\mathcal J(t)}{2w(r)},
   &0<r<t,\\[2mm]
  \dfrac{b(r)\mathcal I(t)}{2w(r)},
   &r>t.
 \end{cases}
\]
Using the preceding derivative identity and the
Wronskian, we obtain
\begin{equation}\label{eq:sourcecum-indicator-derivative}
 -\phi_t'(r)=
 \frac{\mathcal I(\min\{r,t\})
       \mathcal J(\max\{r,t\})}
      {4r^mw(r)^2}>0,
 \qquad r>0.
\end{equation}
The derivatives from both sides agree at $r=t$.
Since
$Pe_t(r)=1-\phi_t(r) -\frac{\nu((t,\infty))}{\nu((0,\infty))}$,
it follows that $Pe_t$ is strictly increasing.

\medskip
\noindent\textbf{Step 4. Reversibility and positive pairings.}
For bounded $\xi,\eta$, symmetry of $k$ gives
\[
 \int\xi P\eta\dd\nu
=\frac{\sigma_N}{2}
 \iint k(r,s)v(r)^2v(s)^2
 \xi(r)\eta(s)r^ms^m\dd r\dd s=\int\eta P\xi\dd\nu.
\]
Since $P1=1$, we also have
$\int P\eta\dd\nu=\int\eta\dd\nu$.
Positivity and invariance extend $P$ to a
contraction on $L^1(\nu)$. By definition, $\int e_s\dd\nu=0$, and invariance
gives $\int Pe_t\dd\nu=0$. Therefore,
\[
 \begin{aligned}
 \langle ve_s,\mathcal B_{\alpha,U}(ve_t)
 \rangle_{L^2(\R^N)}&=2\int e_sPe_t\dd\nu\\
 &=\frac1{\nu((0,\infty))}
 \iint
 [e_s(r)-e_s(q)]
 [Pe_t(r)-Pe_t(q)]
 \dd\nu(r)\dd\nu(q)>0.
 \end{aligned}
\]
Indeed, $e_s$ is nondecreasing and $Pe_t$ is
strictly increasing by Step~3. The integrand is
nonnegative and strictly positive whenever
$q<s<r$. This region has positive
$\nu\otimes\nu$ measure since $v,w>0$.
\end{proof}

We now transfer the cumulative sign in
Proposition~\ref{prop:all-parameter-source} through
the normalized resolvent $P$. Define
\[
 F(r)=\frac{1+\alpha(\cR_\alpha w)(r)}{w(r)},
 \quad
 c=\frac{\int_0^\infty F\dd\nu}{\nu((0,\infty))},\quad
 \Gamma(r)=\int_0^r(F-c)\dd\nu.
\]
Since $\cR_\alpha w$ is bounded and $v\in L^2(\R^N)$,
we have
\[
 \int_0^\infty F\dd\nu
 =\int_{\R^N}v^2(1+\alpha\cR_\alpha w)\dd x<\infty.
\]
In particular, $c$ is well defined and
$\Gamma(0)=\Gamma(\infty)=0$.

\begin{lemma}\label{lem:source-cumulative}
Set
\[
 A_*(r)=\frac{2\alpha(1+w(r))}{v(r)^2},
 \qquad
 H(r)=\int_0^r(A_*(s)-c)n(s)\dd s.
\]
Then $PA_*=F$, and
\begin{equation}\label{eq:source-Markov-identity}
 c=\frac{\displaystyle\int_{\R^N}
 (v^2+2\alpha w^2)\dd x}
 {\displaystyle\int_{\R^N}v^2w\dd x}=\frac{\displaystyle\alpha\int_{\R^N}
 (w+w^2)\dd x}
 {\displaystyle\int_{\R^N}(v^2/2)w\dd x}.
\end{equation}
Moreover, with $\mathcal I,\mathcal J$ defined in the
proof of Lemma~\ref{lem:criterion-green},
\begin{equation}\label{eq:sourcecum-positive-kernel}
 \frac{\Gamma(r)}{\sigma_N}
 =\int_0^\infty H(t)
 \frac{\mathcal I(\min\{r,t\})
       \mathcal J(\max\{r,t\})}
      {4t^mw(t)^2}\dd t,
 \qquad r>0.
\end{equation}
In particular, $\Gamma(r)<0$ for every $r>0$.
\end{lemma}

\begin{proof}
\noindent\textbf{Step 1. The source identity and normalization.}
Since
$A_*(r)n(r)=2\alpha(w(r)+w(r)^2)r^m$,
the exponential decay of $w$ implies
$A_*\in L^1(\nu)$. Moreover,
$v^2A_*=2\alpha(1+w)$ is bounded.
Using $\cR_\alpha1=1/\alpha$, we obtain
\[
 PA_*=\frac{\cR_\alpha(v^2A_*)}{2w}=\frac{\alpha\cR_\alpha(1+w)}w
 =\frac{1+\alpha\cR_\alpha w}w=F.
\]
The invariance of $\nu$ under $P$, established
in Lemma~\ref{lem:criterion-green}, gives
\[
 \int_0^\infty F\dd\nu
 =\int_0^\infty A_*\dd\nu
 =2\alpha\int_{\R^N}(w+w^2)\dd x.
\]
On the other hand, self-adjointness of
$\cR_\alpha$ and $\cR_\alpha(v^2)=2w$ yield
\[
 \int_{\R^N}v^2\cR_\alpha w\dd x
 =\int_{\R^N}w\cR_\alpha(v^2)\dd x
 =2\int_{\R^N}w^2\dd x.
\]
Integrating the second equation of
\eqref{eq:system} over $\R^N$ gives
$\int_{\R^N}v^2\dd x =2\alpha\int_{\R^N}w\dd x$.
The integrations are justified by the
exponential decay of $v,w$ and their derivatives.
These identities prove
\eqref{eq:source-Markov-identity}. In particular, $c$ agrees with the constant in
Proposition~\ref{prop:all-parameter-source}, and
$H(r)=\int_0^r [2\alpha(w+w^2)-cv^2w]s^m\dd s$.
Thus Proposition~\ref{prop:all-parameter-source}
gives $H(r)<0$ for every $r>0$, with
$H(0)=H(\infty)=0$.

\medskip
\noindent\textbf{Step 2. Transfer by reversibility.}
For fixed $r>0$, let $\phi_r(t)=(P\mathbf1_{(0,r)})(t).$
Since $A_*-c\in L^1(\nu)$ and
$P(A_*-c)=F-c$, reversibility and the
$L^1(\nu)$ extension of $P$ give
\[
 \frac{\Gamma(r)}{\sigma_N}=\frac1{\sigma_N}
 \int\mathbf1_{(0,r)}P(A_*-c)\dd\nu=\frac1{\sigma_N}
 \int\phi_r(A_*-c)\dd\nu=\int_0^\infty\phi_r(t)H'(t)\dd t.
\]

\medskip
\noindent\textbf{Step 3. Integration by parts and strict sign.}
By \eqref{eq:sourcecum-indicator-derivative},
\[
 -\phi_r'(t)=
 \frac{\mathcal I(\min\{r,t\})
       \mathcal J(\max\{r,t\})}
      {4t^mw(t)^2}>0.
\]
Moreover, $0\le\phi_r\le1$, and $\phi_r$
is nonincreasing. Hence, $\int_0^\infty|\phi_r'(t)|\dd t\le1.$
Since $H'\in L^1(0,\infty)$ and
$H(0)=H(\infty)=0$, the function $H$ is bounded
and the boundary terms in integration by parts
vanish. Therefore,
$\frac{\Gamma(r)}{\sigma_N} =-\int_0^\infty\phi_r'(t)H(t)\dd t$.
The integral is absolutely convergent.
Substituting the derivative formula proves
\eqref{eq:sourcecum-positive-kernel}.

Finally, $\mathcal I,\mathcal J>0$ on
$(0,\infty)$, while $H(t)<0$ for every $t>0$
by Proposition~\ref{prop:all-parameter-source}.
Thus $\Gamma(r)<0$ for every $r>0$.
\end{proof}

\subsection{A nondecreasing Rayleigh maximizer}

The identity $(-\Delta+1-w)v=0$ gives a
ground-state representation for the local quadratic form
\[
 \mathfrak a_U[h]
 :=\int_{\R^N}\left(
 |\nabla h|^2+(1-w)h^2\right)\dd x,
 \qquad h\in H^1(\R^N).
\]
The strict positivity in Lemma~\ref{lem:criterion-green}
allows us to replace the derivative of $h/v$ by its
absolute value without decreasing the nonlocal quadratic
form. This derivative rearrangement was used for the
Choquard equation in \cite[Lemma~4.2]{FLZ}.
We verify the required approximation in the present
energy space.

\begin{lemma}
\label{lem:criterion-maximizer}
There exists $c_{\mathrm{loc}}>0$ such that
\begin{equation}\label{eq:criterion-A-coercivity}
 \mathfrak a_U[h]\ge
 c_{\mathrm{loc}}\|h\|_{H^1}^2,
 \qquad h\in T_U.
\end{equation}
Moreover, the number
\begin{equation}\label{eq:criterion-tau}
 \tau=\sup_{h\in T_U\setminus\{0\}}
 \frac{\langle h,\mathcal B_{\alpha,U}h\rangle}
 {\mathfrak a_U[h]}
\end{equation}
is positive and attained. A maximizer can be chosen
in the form $h=v\eta$, where $\eta$ is locally absolutely
continuous, nonconstant, and nondecreasing on $(0,\infty)$.
It satisfies
\begin{equation}\label{eq:criterion-generalized-eigen}
 \tau(-\Delta+1-w)h
 =\mathcal B_{\alpha,U}h
 \qquad\text{in }H^{-1}_{\mathrm{rad}}(\R^N).
\end{equation}
Here $H^{-1}_{\mathrm{rad}}(\R^N)$ is the dual of
$H^1_{\mathrm{rad}}(\R^N)$.
\end{lemma}

\begin{proof}
\noindent\textbf{Step 1. Ground-state representation.}
Since $(-\Delta+1-w)v=0$ and $v>0$, integration
by parts gives, for $h\in C_c^\infty(\R^N)$,
\begin{equation}\label{eq:criterion-ground-transform}
 \mathfrak a_U[h]
 =\int_{\R^N}v^2
 \left|\nabla\frac hv\right|^2\dd x.
\end{equation}
This identity extends to every $h\in H^1(\R^N)$.
Indeed, choose $h_j\in C_c^\infty(\R^N)$ with
$h_j\to h$ in $H^1$. Applying the identity
to $h_j-h_k$ shows that
$v\nabla(h_j/v)$ is Cauchy in $L^2$.
Since $v$ is smooth and strictly positive,
$h_j/v\to h/v$ in $H^1$ on every compact set.
The weighted gradient therefore converges to
$v\nabla(h/v)$, and continuity of
$\mathfrak a_U$ gives \eqref{eq:criterion-ground-transform}. In particular, $\mathfrak a_U[h]\ge0$,
with equality if and only if $h$ is a multiple of $v$.

\medskip
\noindent\textbf{Step 2. Coercivity on $T_U$.}
Multiplication by $\sqrt w$ is compact from
$H^1(\R^N)$ to $L^2(\R^N)$. Indeed, Rellich
compactness applies on bounded balls, while
\[
 \|\sqrt w\,h\|_{L^2(\{|x|>R\})}
 \le\sup_{|x|>R}\sqrt{w(x)}\,\|h\|_2,
\]
and the supremum tends to zero as $R\to\infty$.

Suppose that \eqref{eq:criterion-A-coercivity}
fails. Then there exist $h_j\in T_U$ such that $ \|h_j\|_{H^1}=1,\, \mathfrak a_U[h_j]\to0.$
Passing to a subsequence, we have
$h_j\rightharpoonup h$ in $H^1$, with
$h\in T_U$. Since
$\mathfrak a_U[h_j] =1-\int_{\R^N}wh_j^2\dd x$,
compactness gives
\[
 \int_{\R^N}wh^2\dd x
 =\lim_{j\to\infty}\int_{\R^N}wh_j^2\dd x=1.
\]
Weak lower semicontinuity yields
\[
 0\le\mathfrak a_U[h]
 =\|h\|_{H^1}^2-\int_{\R^N}wh^2\dd x
 \le0.
\]
By Step~1, $h$ is a multiple of $v$.
Since $h\in T_U$ and
$\int_{\R^N}v^2w\dd x>0$, we obtain
$h=0$, contradicting $\int wh^2\dd x=1$.
This proves \eqref{eq:criterion-A-coercivity}.

\medskip
\noindent\textbf{Step 3. Attainment of the Rayleigh quotient.}
For every nonzero $h\in H^1(\R^N)$,
positivity of the Fourier multiplier
$(|\xi|^2+\alpha)^{-1}$ gives
\[
 \langle h,\mathcal B_{\alpha,U}h\rangle
 =\langle vh,\cR_\alpha(vh)\rangle>0.
\]
Moreover, positivity and symmetry of the
convolution kernel, together with
$2v(x)v(y)|h(x)h(y)| \le v(x)^2h(y)^2+v(y)^2h(x)^2$,
give
\[
 \langle h,\mathcal B_{\alpha,U}h\rangle\le\int_{\R^N}\cR_\alpha(v^2)h^2\dd x=2\int_{\R^N}wh^2\dd x.
\]
Consequently, \eqref{eq:criterion-A-coercivity}
implies $0<\tau<\infty$.

The nonlocal quadratic form is weakly continuous
on bounded subsets of $H^1$. To see this, suppose
$h_j\rightharpoonup h$ in $H^1$. The compactness
established in Step~2 gives $ \int_{\R^N}w(h_j-h)^2\dd x\to0.$
Hence
$\langle h_j-h,\mathcal B_{\alpha,U}(h_j-h) \rangle\to0$.
The Cauchy--Schwarz inequality for the positive
form of $\mathcal B_{\alpha,U}$ then yields
\[
 \langle h_j,\mathcal B_{\alpha,U}h_j\rangle
 \to\langle h,\mathcal B_{\alpha,U}h\rangle.
\]

Let $(h_j)\subset T_U$ be a maximizing sequence
normalized by $\mathfrak a_U[h_j]=1$.
By Step~2, it is bounded in $H^1$. Passing to
a subsequence, $h_j\rightharpoonup h\in T_U$.
The preceding continuity and weak lower
semicontinuity give $\langle h,\mathcal B_{\alpha,U}h\rangle=\tau,\,
 \mathfrak a_U[h]\le1.$
Since $\tau>0$, we have $h\ne0$, and the
definition of $\tau$ implies
$\tau =\langle h,\mathcal B_{\alpha,U}h\rangle \le\tau\mathfrak a_U[h]\le\tau$.
Thus $\mathfrak a_U[h]=1$, and $h$ attains
the supremum.

\medskip
\noindent\textbf{Step 4. Derivative rearrangement.}
Let $h=v\eta\in T_U$ be nonzero.
By Step~1, $\eta\in H^1_{\mathrm{loc}}(0,\infty)$ and
\[
 \sigma_N\int_0^\infty
 v^2|\eta'|^2r^m\dd r=\mathfrak a_U[h]<\infty.
\]
For $R>1$, set $I_R=[R^{-1},R]$ and define
\[
 q_R(r)=\int_1^r\mathbf1_{I_R}(s)\eta'(s)\dd s,
 \qquad
 \widetilde q_R(r)
 =\int_1^r\mathbf1_{I_R}(s)|\eta'(s)|\dd s.
\]
Subtract their $\nu$-means:
\[
 \eta_R=q_R-\frac{\int q_R\dd\nu}{\nu((0,\infty))},
 \qquad
 \widetilde\eta_R
 =\widetilde q_R
 -\frac{\int\widetilde q_R\dd\nu}{\nu((0,\infty))}.
\]
These functions are bounded and constant near
zero and infinity. Moreover,
$v\eta_R,v\widetilde\eta_R\in T_U$.

By Steps~1--2,
\[
 \begin{aligned}
 c_{\mathrm{loc}}
 \|v(\eta_R-\eta)\|_{H^1}^2
 &\le\sigma_N\int_0^\infty
 v^2|\mathbf1_{I_R}-1|^2|\eta'|^2r^m\dd r\rightarrow0,
 \end{aligned}
\]
and
\[
 \begin{aligned}
 c_{\mathrm{loc}}
 \|v(\widetilde\eta_R-\widetilde\eta_S)\|_{H^1}^2
 &\le\sigma_N\int_0^\infty
 v^2|\mathbf1_{I_R}-\mathbf1_{I_S}|^2
 |\eta'|^2r^m\dd r\rightarrow0
 \qquad(R,S\to\infty).
 \end{aligned}
\]
Thus $v\widetilde\eta_R$ converges in $H^1$
to some $v\widetilde\eta\in T_U$.
On compact subintervals of $(0,\infty)$,
division by $v$ preserves $H^1$ convergence.
Consequently, $\widetilde\eta$ is locally
absolutely continuous and
$\widetilde\eta'=|\eta'|$ almost everywhere on $(0,\infty)$.
In particular, $\widetilde\eta$ is
nondecreasing and $ \mathfrak a_U[v\widetilde\eta]
 =\mathfrak a_U[v\eta].$
 
It remains to compare the nonlocal terms.
Let $\zeta$ be locally absolutely continuous,
with compactly supported derivative and
$\int\zeta\dd\nu=0$.
Fubini's theorem gives
$\zeta(r)=\int_0^\infty e_t(r)\zeta'(t)\dd t$.
This also holds after multiplication by $v$
as a Bochner integral in $L^2$, since
$\|ve_t\|_2\le\|v\|_2$ and $\zeta'\in L^1$.
Define
\[
 \mathcal K(s,t)
 :=\langle ve_s,\mathcal B_{\alpha,U}(ve_t)
 \rangle_{L^2(\R^N)}.
\]
By Lemma~\ref{lem:criterion-green},
$\mathcal K(s,t)>0$ for all $s,t>0$.
It is symmetric, and
$|\mathcal K(s,t)| \le\|\mathcal B_{\alpha,U}\|_{L^2\to L^2} \|v\|_2^2$.
Hence the preceding representation and Fubini's
theorem give
\[
 \langle v\zeta,\mathcal B_{\alpha,U}(v\zeta)\rangle
 =\iint\zeta'(s)\zeta'(t)
 \mathcal K(s,t)\dd s\dd t.
\]
Applying this identity to $\eta_R$ and
$\widetilde\eta_R$, we obtain
\[
 \langle v\widetilde\eta_R,
 \mathcal B_{\alpha,U}(v\widetilde\eta_R)\rangle
 -\langle v\eta_R,
 \mathcal B_{\alpha,U}(v\eta_R)\rangle=4\iint_{I_R\times I_R}
 (\eta')_+(s)(\eta')_-(t)
 \mathcal K(s,t)\dd s\dd t\ge0,
\]
where $a_+=\max\{a,0\}$ and
$a_-=\max\{-a,0\}$. Passing to the strong $H^1$ limits yields
\[
 \langle v\widetilde\eta,
 \mathcal B_{\alpha,U}(v\widetilde\eta)\rangle
 \ge
 \langle v\eta,\mathcal B_{\alpha,U}(v\eta)\rangle.
\]
Thus derivative rearrangement preserves the
denominator of \eqref{eq:criterion-tau} and
does not decrease its numerator.
Applied to a maximizer, it gives another
maximizer with nondecreasing quotient.
The quotient is nonconstant because
$\mathfrak a_U[v\widetilde\eta]
=\mathfrak a_U[h]>0$.

\medskip
\noindent\textbf{Step 5. The generalized eigenvalue equation.}
Let $h$ be the maximizer obtained in Step~4.
Differentiating the Rayleigh quotient along
$h+\varepsilon\varphi$, for $\varphi\in T_U$,
gives
\[
 \langle\varphi,\mathcal B_{\alpha,U}h\rangle
 =\tau\mathfrak a_U(h,\varphi),
\]
where $\mathfrak a_U(h,\varphi)$ denotes
the bilinear form associated with $\mathfrak a_U$.

The same identity holds for $\varphi=v$.
Indeed, $(-\Delta+1-w)v=0$ gives
$\mathfrak a_U(h,v)=0$, while
\[
 \langle v,\mathcal B_{\alpha,U}h\rangle
 =\langle\mathcal B_{\alpha,U}v,h\rangle
 =2\int_{\R^N}vwh\dd x=0.
\]
Since $\int_{\R^N}v^2w\dd x>0$,
$H^1_{\mathrm{rad}}(\R^N) =T_U\oplus\spanop\{v\}$.
The variational identity therefore holds
for every radial $H^1$ test function, which
proves \eqref{eq:criterion-generalized-eigen}.
\end{proof}

\subsection{Dilation and the strict spectral inequality}

Spatial dilation changes both mass coefficients in
\eqref{eq:system}. Differentiating the rescaled system
produces a term involving $\alpha\cR_\alpha w$.
The following lemma also gives an identity for
the integral of $\eta v^2x\cdot\nabla w$, with a
strictly positive remainder when $\eta$ is
nonconstant and nondecreasing.

\begin{lemma}
\label{lem:screened-dilation}
Set $S=v+\frac12x\cdot\nabla v$. Then
\begin{equation}\label{eq:screened-dilation}
 \cS_{\alpha,U}S=-v-\alpha v\cR_\alpha w,
 \qquad
 (-\Delta+1-w)S
 =(w-1)v+\frac12v\,x\cdot\nabla w.
\end{equation}
Let $\eta\in L^\infty(0,\infty)\cap
AC_{\mathrm{loc}}(0,\infty)$ have compactly supported
derivative and satisfy $\int_0^\infty\eta\dd\nu=0$.
Define
\[
 \begin{aligned}
 D_\alpha[\eta]
 :=\iint_{\R^N\times\R^N}
 &v(x)^2v(y)^2
 \frac{-G_\alpha'(|x-y|)}{|x-y|}\cdot[\eta(|x|)-\eta(|y|)]
 (|x|^2-|y|^2)\dd x\dd y.
 \end{aligned}
\]
Then
\begin{equation}\label{eq:screened-covariance}
 \int_{\R^N}\eta v^2x\cdot\nabla w\dd x
 =-\alpha\int_{\R^N}\eta v^2\cR_\alpha w\dd x
 -\frac18D_\alpha[\eta].
\end{equation}
If $\eta$ is nondecreasing and nonconstant,
then $D_\alpha[\eta]>0$.
\end{lemma}

\begin{proof}
\noindent\textbf{Step 1. Dilation identities.}
For $t>0$, define $ v_t(x)=tv(\sqrt t\,x),\,
 w_t(x)=tw(\sqrt t\,x).$
These functions satisfy
\[
 -\Delta v_t+tv_t=v_tw_t,
 \qquad
 -\Delta w_t+t\alpha w_t=\frac12v_t^2.
\]
Their derivatives at $t=1$ are
$S=v+\frac12x\cdot\nabla v$ and $Z:=w+\frac12x\cdot\nabla w$.
Differentiating the rescaled equations at $t=1$
gives
\[
 (-\Delta+1-w)S-vZ=-v,\quad
 (-\Delta+\alpha)Z=vS-\alpha w.
\]
Hence $ Z=\cR_\alpha(vS)-\alpha\cR_\alpha w.$
Substitution into the first identity yields
$\cS_{\alpha,U}S=-v-\alpha v\cR_\alpha w$.
Using the definition of $Z$ instead gives
$(-\Delta+1-w)S =(w-1)v+\frac12v\,x\cdot\nabla w$.
The smoothness and exponential decay of all
fixed-order derivatives of $v,w$ justify the
differentiation in $H^2(\R^N)$.

\medskip
\noindent\textbf{Step 2. The screened kernel identity.}
Let $ p_t(x)=(4\pi t)^{-N/2}e^{-|x|^2/(4t)}.$
Since $p_t*p_s=p_{t+s}$, the heat-kernel
representation gives
\[
 (G_\alpha*G_\alpha)(x)=\int_0^\infty\int_0^\infty
 e^{-\alpha(t+s)}p_{t+s}(x)\dd t\dd s=\int_0^\infty
 t e^{-\alpha t}p_t(x)\dd t.
\]
Consequently,
$\partial_\alpha G_\alpha=-G_\alpha*G_\alpha$.
On the other hand, a change of variables gives
$G_\alpha(r) =\alpha^{(N-2)/2}G_1(\sqrt\alpha\,r)$.
Differentiating with respect to $\alpha$ yields
\begin{equation}\label{eq:screened-kernel-dilation}
 -rG_\alpha'(r)
 =(N-2)G_\alpha(r)
 +2\alpha(G_\alpha*G_\alpha)(r),
 \qquad r>0.
\end{equation}
The heat-kernel representation also gives
\[
 \frac{-G_\alpha'(r)}r
 =\frac12\int_0^\infty
 e^{-\alpha t}t^{-1}p_t(r)\dd t>0,
 \qquad r>0.
\]

We record the integrability needed below.
Since $|\nabla p_t(x)|=|x|p_t(x)/(2t)$,
\[
 \int_{\R^N}|\nabla G_\alpha|\dd x
 \le C_N\int_0^\infty
 e^{-\alpha t}t^{-1/2}\dd t<\infty.
\]
Moreover,
\[
 \int_{\R^N}|x||\nabla G_\alpha(x)|\dd x
 =N\int_0^\infty e^{-\alpha t}\dd t
 =\frac N\alpha.
\]
Together with the exponential decay of $v$,
these estimates justify the changes of integration
order and symmetrizations below.

\medskip
\noindent\textbf{Step 3. Symmetrization and covariance.}
For $x,y\in\R^N$, write
$d=|x-y|$, $\eta_x=\eta(|x|)$, and
$\eta_y=\eta(|y|)$. Since
$w=\frac12G_\alpha*v^2$, we have
\[
 \int_{\R^N}\eta v^2x\cdot\nabla w\dd x=\frac12\iint
 \eta_xv(x)^2v(y)^2
 \frac{G_\alpha'(d)}d\,x\cdot(x-y)
 \dd x\dd y.
\]
Exchanging $x$ and $y$, and using
\[
 2(\eta_xx-\eta_yy)\cdot(x-y)
 ={}(\eta_x+\eta_y)d^2+(\eta_x-\eta_y)(|x|^2-|y|^2),
\]
we obtain
\[
 \begin{aligned}
 &\int_{\R^N}\eta v^2x\cdot\nabla w\dd x=\frac18\iint v(x)^2v(y)^2
 \frac{G_\alpha'(d)}d
 \bigl[
 (\eta_x+\eta_y)d^2\\
 &\hspace{36mm}
 +(\eta_x-\eta_y)(|x|^2-|y|^2)
 \bigr]\dd x\dd y.
 \end{aligned}
\]
The second term equals $-D_\alpha[\eta]/8$.

For the first term, use
\eqref{eq:screened-kernel-dilation}.
By symmetry and $\cR_\alpha(v^2)=2w$,
\[
 \iint v(x)^2v(y)^2
 (\eta_x+\eta_y)G_\alpha(x-y)\dd x\dd y=4\int_{\R^N}\eta v^2w\dd x.
\]
Similarly, since
$\cR_\alpha^2(v^2)=2\cR_\alpha w$,
\[
  \iint v(x)^2v(y)^2(\eta_x+\eta_y)
 (G_\alpha*G_\alpha)(x-y)\dd x\dd y=4\int_{\R^N}\eta v^2\cR_\alpha w\dd x.
\]
Combining these identities gives
\[
 \int_{\R^N}\eta v^2x\cdot\nabla w\dd x
 ={}-\frac{N-2}{2}
 \int_{\R^N}\eta v^2w\dd x-\alpha\int_{\R^N}\eta v^2\cR_\alpha w\dd x
 -\frac18D_\alpha[\eta].
\]
The constraint $\int_0^\infty\eta\dd\nu=0$
is equivalent to
$\int_{\R^N}\eta v^2w\dd x=0$.
Thus \eqref{eq:screened-covariance} follows.

\medskip
\noindent\textbf{Step 4. Strict positivity.}
By Step~2,
$-G_\alpha'(d)/d>0$ for every $d>0$.
If $\eta$ is nondecreasing, then
$[\eta(|x|)-\eta(|y|)] (|x|^2-|y|^2)\ge0$.
Hence $D_\alpha[\eta]\ge0$. If $\eta$ is also nonconstant, its continuity
gives two disjoint radial intervals on which
its values are strictly ordered. Since $v>0$
and $-G_\alpha'(d)/d>0$ for $d>0$, the
integrand defining $D_\alpha[\eta]$ is
strictly positive on a set of positive measure.
Therefore $D_\alpha[\eta]>0$.
\end{proof}

The preceding lemmas give $\Gamma(r)<0$ for every
$r>0$. We use this inequality and the screened
dilation identity to prove that the maximal Rayleigh
quotient $\tau$ is strictly less than one. This yields
coercivity of $\mathfrak s_{\alpha,U}$ on $T_U$,
radial Morse index one, and trivial radial kernel.

\begin{proposition}
\label{prop:criterion}
Suppose that $\Gamma(r)<0$ for every $r>0$.
Then there exists $c_*>0$ such that
\[
 \mathfrak s_{\alpha,U}[g]
 \ge c_*\|g\|_{H^1}^2,
 \qquad g\in T_U.
\]
Moreover,
$\ind_{\mathrm{rad}}\cS_{\alpha,U}=1$
and
\[
 \ker\cS_{\alpha,U}
 \cap H^1_{\mathrm{rad}}(\R^N)=\{0\}.
\]
In particular, these conclusions hold for every
$\alpha>0$ and every centered positive finite-energy
solution of \eqref{eq:system}.
\end{proposition}

\begin{proof}
Let $h=v\eta\in T_U$ be the maximizer from
Lemma~\ref{lem:criterion-maximizer}, with $\eta$
nondecreasing and nonconstant. Define
\[
 M_\eta=\int_{\R^N}v^2\eta\dd x,
 \quad
 K_\eta=\int_{\R^N}v^2\eta\cR_\alpha w\dd x,\quad
 J_\eta=\int_{\R^N}v^2\eta\,x\cdot\nabla w\dd x.
\]
All three integrals are finite. Indeed, they are
the $L^2$ pairings of $h$ with $v$,
$v\cR_\alpha w$, and $v\,x\cdot\nabla w$,
respectively. These functions belong to $L^2$
by the boundedness of $\cR_\alpha w$ and the
exponential decay of $v,w$ and their derivatives.

\medskip
\noindent\textbf{Step 1. Positivity of $M_\eta$.}
Since $\eta$ is nondecreasing, nonconstant, and
has zero $\nu$-mean, it takes both positive and
negative values. We may choose $r_0>0$ such that
$\eta\le0$ on $(0,r_0)$ and $\eta\ge0$ on
$(r_0,\infty)$. The strict decrease of $w$ gives
\[
 0=\int_{\R^N}v^2\eta w\dd x=\int_{\R^N}v^2\eta
   (w-w(r_0))\dd x+w(r_0)M_\eta<w(r_0)M_\eta.
\]
Thus $M_\eta>0$.

\medskip
\noindent\textbf{Step 2. Pairing with the dilation derivative.}
Let $S=v+\frac12x\cdot\nabla v$.
The generalized eigenvalue equation
\eqref{eq:criterion-generalized-eigen} gives $ \tau\mathfrak a_U(h,S)
 =\langle h,\mathcal B_{\alpha,U}S\rangle.$
By \eqref{eq:screened-dilation},
\[
 \langle h,\mathcal B_{\alpha,U}S\rangle=\mathfrak a_U(h,S)
   -\langle h,\cS_{\alpha,U}S\rangle=\mathfrak a_U(h,S)+M_\eta+\alpha K_\eta.
\]
The second identity in
\eqref{eq:screened-dilation}, together with
$\int_{\R^N}v^2w\eta\dd x=0$, yields
$\mathfrak a_U(h,S) =-M_\eta+\frac12J_\eta$.
Consequently,
\begin{equation}\label{eq:criterion-scaling-pairing}
 (1-\tau)\left(M_\eta-\frac12J_\eta\right)
 =M_\eta+\alpha K_\eta.
\end{equation}

\medskip
\noindent\textbf{Step 3. Extension of the covariance identity.}
The quotient $\eta$ need not be bounded.
Let $\eta_R$ be the centered truncations
constructed in the proof of
Lemma~\ref{lem:criterion-maximizer}. They satisfy $ \eta_R'=\mathbf1_{I_R}\eta',\,I_R=[R^{-1},R],$
and
\[
 \int_0^\infty\eta_R\dd\nu=0,
 \qquad
 v\eta_R\longrightarrow v\eta
 \quad\text{in }H^1(\R^N).
\]
Since $\eta'\ge0$, each $\eta_R$ is bounded,
nondecreasing, and has compactly supported
derivative. Lemma~\ref{lem:screened-dilation}
therefore gives
$J_{\eta_R} =-\alpha K_{\eta_R} -\frac18D_\alpha[\eta_R]$.

The strong $L^2$ convergence of $v\eta_R$
implies $ J_{\eta_R}\to J_\eta,\,
 K_{\eta_R}\to K_\eta.$
For $0<s<r$, we have
\[
 \eta_R(r)-\eta_R(s)
 =\int_s^r\mathbf1_{I_R}(t)\eta'(t)\dd t
 \uparrow\eta(r)-\eta(s).
\]
Since $\eta$ is nondecreasing, the integrands
defining $D_\alpha[\eta_R]$ are nonnegative and
increase pointwise as $R\to\infty$.
The monotone convergence theorem gives $ D_\alpha[\eta_R]\uparrow D_\alpha[\eta],$
where the limit is initially allowed to be
infinite. The preceding identity and the
convergence of $J_{\eta_R},K_{\eta_R}$ show that
this limit is finite and
$J_\eta=-\alpha K_\eta-\frac18D_\alpha[\eta]$.
Moreover, $\eta$ is locally absolutely continuous,
nondecreasing, and nonconstant. The strict
positivity of $v$ and $-G_\alpha'(r)/r$ therefore
gives $ 0<D_\alpha[\eta]<\infty.$

\medskip
\noindent\textbf{Step 4. Positivity from the cumulative sign.}
For the centered truncations $\eta_R$, the
definition of $\Gamma$ and integration by parts
give
\[
 \int_0^\infty\eta_R F\dd\nu
 =\int_0^\infty\eta_R(F-c)\dd\nu=-\int_0^\infty
   \mathbf1_{I_R}(r)\eta'(r)\Gamma(r)\dd r.
\]
The boundary terms vanish because $\eta_R$ is
constant near both endpoints and
$\Gamma(0)=\Gamma(\infty)=0$.

On the other hand,
\[
 \int_0^\infty\eta_R F\dd\nu
 =\int_{\R^N}v^2\eta_R
 (1+\alpha\cR_\alpha w)\dd x.
\]
Since $v\eta_R\to v\eta$ in $L^2$ and
$v(1+\alpha\cR_\alpha w)\in L^2$, the last
integral converges to $M_\eta+\alpha K_\eta$.

As $\eta'\ge0$ and $\Gamma<0$, the integrands
on the right-hand side of the preceding
integration-by-parts identity are nonnegative
and increase with $R$. Monotone convergence
therefore yields
$M_\eta+\alpha K_\eta =-\int_0^\infty\eta'(r)\Gamma(r)\dd r>0$.
The strict inequality follows because $\eta$
is locally absolutely continuous, nondecreasing,
and nonconstant, so $\eta'>0$ on a set of
positive measure.

\medskip
\noindent\textbf{Step 5. Strict spectral inequality and coercivity.}
Substituting the identity from Step~3 into
\eqref{eq:criterion-scaling-pairing}, we obtain
\begin{equation}\label{eq:criterion-spectral-identity}
 (1-\tau)\left(
 M_\eta+\frac{\alpha}{2}K_\eta
 +\frac1{16}D_\alpha[\eta]\right)
 =M_\eta+\alpha K_\eta.
\end{equation}
By Steps~1, 3, and 4,
\[
 \begin{aligned}
 M_\eta+\frac{\alpha}{2}K_\eta
 +\frac1{16}D_\alpha[\eta]
 &=\frac12M_\eta
   +\frac12(M_\eta+\alpha K_\eta)
   +\frac1{16}D_\alpha[\eta]>0.
 \end{aligned}
\]
The right-hand side of
\eqref{eq:criterion-spectral-identity} is also
strictly positive. Hence $\tau<1$.

For every $g\in T_U$, the definition of $\tau$
and \eqref{eq:criterion-A-coercivity} give
\[
 \mathfrak s_{\alpha,U}[g]
 =\mathfrak a_U[g]
   -\langle g,\mathcal B_{\alpha,U}g\rangle\ge(1-\tau)\mathfrak a_U[g]\ge(1-\tau)c_{\mathrm{loc}}
   \|g\|_{H^1}^2.
\]
Thus the asserted coercivity holds with
$c_*=(1-\tau)c_{\mathrm{loc}}>0$.

It remains to identify the radial Morse index
and kernel. Since $ \cS_{\alpha,U}v=-2vw,$
we have
$\mathfrak s_{\alpha,U}[v] =-2\int_{\R^N}v^2w\dd x<0$.
Moreover, $T_U$ has codimension one, and
\[
 \mathfrak s_{\alpha,U}(v,g)
 =-2\int_{\R^N}vwg\dd x=0,
 \qquad g\in T_U.
\]
The decomposition
$H^1_{\mathrm{rad}}(\R^N)
=T_U\oplus\spanop\{v\}$
therefore shows that
$\ind_{\mathrm{rad}}\cS_{\alpha,U}=1$.

Finally, suppose that
$g\in H^1_{\mathrm{rad}}(\R^N)$ satisfies
$\cS_{\alpha,U}g=0$ weakly. Testing against $v$
gives
$0=\langle g,\cS_{\alpha,U}v\rangle =-2\int_{\R^N}vwg\dd x$.
Thus $g\in T_U$, and coercivity yields $g=0$. For every $\alpha>0$,
Proposition~\ref{prop:all-parameter-source}
and Lemma~\ref{lem:source-cumulative} give
$\Gamma(r)<0$ for all $r>0$.
No minimizing assumption on $U$ has been used.
\end{proof}

\section{Compactness and global continuation}
\label{sec:compactness}

In this section, we establish compactness of centered positive
finite-energy solutions for $\alpha$ in compact
subsets of $(0,\infty)$. The component comparison
reduces any blow-up limit to $-\Delta Z=Z^2$,
which has no nontrivial bounded positive radial
solution for $1\le N\le5$. A radial energy identity
excludes nonzero limits at infinity, and exterior
comparison gives uniform exponential decay.
We then combine compactness, radial invertibility
from Section~\ref{sec:criterion}, and uniqueness
at $\alpha=1$ to prove uniqueness for every
$\alpha>0$, smooth dependence on $\alpha$, and
uniform constrained coercivity on compact
parameter intervals.

\subsection{Comparison and uniform bounds}

As before, set $u=v/\sqrt2$. The system becomes
$-\Delta u+u=uw$ and $-\Delta w+\alpha w=u^2$.
We first establish a pointwise comparison
independent of the size of the solution.
In particular, the two components have the
same limit under any normalization whose
amplitude tends to infinity.

\begin{lemma}\label{lem:comparison}
Let $\alpha>0$ and let $(v,w)$ be a positive
finite-energy solution of \eqref{eq:system}.
Then
\begin{equation}\label{eq:component-order}
 \begin{cases}
 0<u-w<\alpha-1,&\alpha>1,\\
 u=w,&\alpha=1,\\
 0<w-u<1-\alpha,&0<\alpha<1.
 \end{cases}
\end{equation}
In particular,
$\|u-w\|_\infty\le|\alpha-1|$.
If the solution is centered, then
\begin{equation}\label{eq:center-comparison}
 w(0)\ge1,\qquad
 u(0)\ge\min\{1,\alpha\}>0.
\end{equation}
\end{lemma}

\begin{proof}
Set $h=u-w$. Subtracting the two equations gives
$(-\Delta+\alpha+u)h=(\alpha-1)u$.
If $\alpha=1$, testing this equation with
$h\in H^1(\R^N)$ yields
\[
 \int_{\R^N}
 \left(|\nabla h|^2+(1+u)h^2\right)\dd x=0.
\]
Hence $h=0$. Suppose $\alpha\ne1$ and set
$\theta=h/(\alpha-1)$. Then
\[
 (-\Delta+\alpha+u)\theta=u,
 \qquad
 (-\Delta+\alpha+u)(1-\theta)=\alpha.
\]
By Lemma~\ref{lem:elliptic}, $\theta$ is smooth
and tends to zero at infinity. Since
$\alpha+u>0$ and both right-hand sides are
strictly positive, the maximum principle gives
$\theta>0$ and $1-\theta>0$ on $\R^N$.
Thus, $0<\theta<1.$
Multiplying by $\alpha-1$ gives
\eqref{eq:component-order}.

Now suppose the solution is centered.
Both $u$ and $w$ attain their maxima at the origin.
The first equation gives
$0\le-\Delta u(0) =u(0)(w(0)-1)$,
and hence $w(0)\ge1$. If $\alpha\ge1$,
\eqref{eq:component-order} gives
$u(0)\ge w(0)\ge1$.
If $0<\alpha<1$, then
$u(0)>w(0)-(1-\alpha)\ge\alpha$.
This proves \eqref{eq:center-comparison}.
\end{proof}

The comparison in Lemma~\ref{lem:comparison} implies
that both components have the same limit under blow-up
normalization. The limit solves $-\Delta Z=Z^2$.
For $3\le N\le5$, this is the subcritical case of
the Liouville theorem of Gidas and Spruck~\cite{GS}.
We give a direct proof using the radial equation.

\begin{lemma}\label{lem:bounds}
Let $1\le N\le5$ and let $K\Subset(0,\infty)$.
There exists $C=C(N,K)>0$ such that every centered
positive finite-energy solution of \eqref{eq:system}
with $\alpha\in K$ satisfies
$\|v\|_\infty+\|w\|_\infty\le C$.
\end{lemma}

\begin{proof}
Suppose the assertion fails. Set $u=v/\sqrt2$
and choose a sequence of centered positive solutions
$(u_j,w_j)$ with $\alpha_j\in K$ such that
$M_j:=\max\{u_j(0),w_j(0)\}\longrightarrow\infty$.
Since $K$ is compact, there exist $0<a\le b<\infty$
such that $a\le\alpha_j\le b$ for all $j$.

Define
\[
 U_j(y)=M_j^{-1}u_j(M_j^{-1/2}y),
 \qquad
 W_j(y)=M_j^{-1}w_j(M_j^{-1/2}y).
\]
By radial monotonicity,
$0<U_j,W_j\le1$, and the rescaled system is
\[
 -\Delta U_j+M_j^{-1}U_j=U_jW_j,\quad
 -\Delta W_j+\alpha_jM_j^{-1}W_j=U_j^2.
\]
Lemma~\ref{lem:comparison} gives
\[
 \|U_j-W_j\|_\infty
 \le\frac{\max\{|a-1|,|b-1|\}}{M_j}
 \longrightarrow0.
\]
The right-hand sides of the rescaled equations
are uniformly bounded. Interior $W^{2,p}$ estimates,
Sobolev embedding, and Schauder estimates give
uniform $C^{2,\gamma}$ bounds on every fixed ball,
for some $\gamma\in(0,1)$. Passing to a diagonal
subsequence, we obtain a common limit
$U_j,W_j\to Z$ in $C^2_{\mathrm{loc}}(\R^N)$.
The limit is radial, nonincreasing, and satisfies
$-\Delta Z=Z^2$ and $0\le Z\le1$ in $\R^N$.
Since $\max\{U_j(0),W_j(0)\}=1$ and
$|U_j(0)-W_j(0)|\to0$, we have $Z(0)=1$.
The strong maximum principle gives $Z>0$.

For $r>0$, the radial equation yields
$-r^{N-1}Z'(r) =\int_0^r t^{N-1}Z(t)^2\dd t$.
Since $Z$ is nonincreasing, $-Z'(r)\ge\frac rN Z(r)^2.$
Integrating this inequality and using $Z(0)=1$,
we obtain
\[
 \frac1{Z(r)}\ge1+\frac{r^2}{2N},
 \qquad
 Z(r)\le\frac1{1+r^2/(2N)}.
\]

If $N=1$ or $N=2$, set
$c_N=\int_0^1t^{N-1}Z(t)^2\dd t>0$.
For every $r\ge1$, $ -Z'(r)\ge c_Nr^{1-N}.$
Consequently,
$Z(r)\le Z(1)-c_N\int_1^r t^{1-N}\dd t$.
The integral diverges as $r\to\infty$ when
$N\le2$, contradicting $Z>0$.

Now let $3\le N\le5$. The bound
$Z(r)\le C(1+r)^{-2}$ and the radial identity give,
for $r\ge2$,
\[
 |Z'(r)|
 \le Cr^{1-N}\left(
 1+\int_1^r t^{N-5}\dd t\right).
\]
Hence
\[
 |Z'(r)|\le C
 \begin{cases}
 r^{-2},&N=3,\\
 r^{-3}(1+\log r),&N=4,\\
 r^{-3},&N=5.
 \end{cases}
\]
Define
\[
 \mathcal P(r)
 =r^N\left(\frac12Z'(r)^2+\frac13Z(r)^3\right)
 +\frac{N-2}{2}r^{N-1}Z(r)Z'(r).
\]
Using
$Z''=-\frac{N-1}{r}Z'-Z^2$,
differentiation gives
\[
 \begin{aligned}
 \mathcal P'(r)
 &=r^{N-1}\left[
 \left(\frac N2-(N-1)+\frac{N-2}{2}\right)Z'^2
 +\left(\frac N3-\frac{N-2}{2}\right)Z^3
 \right]\\
 &=\frac{6-N}{6}r^{N-1}Z(r)^3>0.
 \end{aligned}
\]
Since $Z$ is smooth and radial,
$\mathcal P(0)=0$. Moreover, the preceding
bounds give, for $r\ge2$,
\[
 |\mathcal P(r)|\le C
 \begin{cases}
 r^{-1},&N=3,\\
 r^{-2}(1+\log^2r),&N=4,\\
 r^{-1},&N=5.
 \end{cases}
\]
Thus $\mathcal P(r)\to0$ as $r\to\infty$,
contradicting $\mathcal P'(r)>0$ and
$\mathcal P(0)=0$.

Therefore $(M_j)$ is bounded, which proves
the asserted uniform estimate.
\end{proof}

\subsection{Compactness of all positive solutions}

Lemma~\ref{lem:bounds} gives uniform $L^\infty$ bounds
and hence local compactness. We first show that every
nontrivial radial limit tends to zero at infinity.
Exterior comparison then gives uniform exponential
decay, which yields convergence in the global
Sobolev spaces.

\begin{proposition}\label{prop:compactness}
Let $1\le N\le5$ and let $K\Subset(0,\infty)$.
For any sequence of centered positive finite-energy
solutions $(v_j,w_j)$ with $\alpha_j\in K$,
there exist a subsequence and $\alpha_*\in K$ such that
$\alpha_j\to\alpha_*$ and
\begin{equation}\label{eq:compactness-convergence}
 (v_j,w_j)\longrightarrow(v_*,w_*)
 \quad\text{in }H^1(\R^N)^2\cap L^\infty(\R^N)^2
\end{equation}
and in $W^{2,q}(\R^N)^2$ for every $1<q<\infty$,
where $(v_*,w_*)$ is a centered positive finite-energy
solution of \eqref{eq:system} at $\alpha_*$.

Moreover, there exist $C,c>0$, depending only on
$N$ and $K$, such that every centered positive
finite-energy solution with $\alpha\in K$ satisfies
\begin{equation}\label{eq:uniform-exponential}
 v(x)+w(x)+|\nabla v(x)|+|\nabla w(x)|
 \le Ce^{-c|x|}.
\end{equation}
\end{proposition}

\begin{proof}
\noindent\textbf{Step 1. Local convergence and positivity.}
By compactness of $K$, we may assume that
$\alpha_j\to\alpha_*\in K$. Put $a=\min K>0$.
Lemma~\ref{lem:bounds} gives uniform $L^\infty$
bounds for $v_j,w_j$. Interior $W^{2,q}$ and
Schauder estimates then give uniform
$C^{2,\gamma}$ bounds on every fixed ball,
for some $\gamma\in(0,1)$.
Passing to a diagonal subsequence, we obtain
$(v_j,w_j)\to(v_*,w_*)$ in $C^2_{\mathrm{loc}}(\R^N)^2$.
The limit is nonnegative, radial, nonincreasing,
and satisfies
\[
 -\Delta v_*+v_*=v_*w_*,
 \qquad
 -\Delta w_*+\alpha_*w_*=\frac12v_*^2.
\]
By \eqref{eq:center-comparison},
$w_*(0)\ge1$ and $v_*(0)\ge\sqrt2\min\{1,a\}>0$.
The maximum principle applied to the two equations
therefore gives $v_*,w_*>0$ on $\R^N$.

\medskip
\noindent\textbf{Step 2. Vanishing of the limit at infinity.}
For each $j$, define
\[
 E_j(r)
 ={}\frac12\bigl(v_j'(r)^2+w_j'(r)^2\bigr)-\frac12\bigl(v_j(r)^2+\alpha_jw_j(r)^2\bigr)
 +\frac12v_j(r)^2w_j(r).
\]
The radial equations give
$E_j'(r) =-\frac{N-1}{r} \bigl(v_j'(r)^2+w_j'(r)^2\bigr)\le0$.
By Lemma~\ref{lem:elliptic}, each original
solution and its first derivatives decay
exponentially. Hence $E_j(\infty)=0$ and
$E_j(r)\ge0$ for every $r\ge0$.
Passing to the local limit yields $ E_*(r)\ge0,\, r\ge0,$
where $E_*$ is defined by the same expression
with $(v_*,w_*,\alpha_*)$.

Since $v_*,w_*$ are bounded and nonincreasing,
there exist $V,W\ge0$ such that
$v_*(r)\to V$ and $w_*(r)\to W$ as $r\to\infty$.
The boundedness of $v_*,w_*$ and their equations
give uniform interior $C^2$ bounds on unit balls
throughout $\R^N$. Thus their radial derivatives
are uniformly continuous on $[1,\infty)$.
These derivatives are nonpositive and integrable
there, so $ v_*'(r)\to0,\, w_*'(r)\to0.$

To identify $V,W$, write the radial equations as
\[
 (r^{N-1}v_*')'=r^{N-1}v_*(1-w_*),\quad
 (r^{N-1}w_*')'=r^{N-1}\left(\alpha_*w_*-\frac12v_*^2\right).
\]
If either right-hand side has a nonzero limiting
coefficient $\ell$, integration from the origin gives
the corresponding derivative
$\ell r/N+o(r)$ as $r\to\infty$,
contradicting its convergence to zero.
Consequently,
$V(1-W)=0$ and $\alpha_*W=\frac12V^2$.
The only nonnegative possibilities are
$(V,W)=(0,0)$ or $(V,W)=(\sqrt{2\alpha_*},1)$.
In the second case, the convergence of the
derivatives gives
\[
 \lim_{r\to\infty}E_*(r)
 =-\frac12(2\alpha_*+\alpha_*)
 +\alpha_*=-\frac{\alpha_*}{2}<0,
\]
contrary to $E_*(r)\ge0$.
Therefore,
$v_*(r)\to0$ and $w_*(r)\to0$ as $r\to\infty$.

\medskip
\noindent\textbf{Step 3. Uniform tails and global convergence.}
Choose $R>1$ such that $w_*(R)<1/4$.
By local convergence, $w_j(R)<1/2$
for all sufficiently large $j$.
Since each $w_j$ is decreasing, $ w_j(r)\le\frac12,\, r\ge R.$
The first equation then gives
\[
 \left(-\Delta+\frac12\right)v_j
 =\left(w_j-\frac12\right)v_j\le0
 \qquad\text{for }|x|\ge R.
\]
Let $C_0$ be a uniform upper bound for
$\|v_j\|_\infty$, and set $ \psi(r)=C_0e^{-(r-R)/2}.$
For $r\ge R$,
\[
 \left(-\Delta+\frac12\right)\psi
 =\left(\frac14+\frac{N-1}{2r}\right)\psi
 \ge0.
\]
Since $v_j(R)\le\psi(R)$ and both functions
tend to zero at infinity, exterior comparison gives
$v_j(r)\le C_0e^{-(r-R)/2}$ for $r\ge R$.

Set $ d=\min\left\{\frac12,\frac{\sqrt a}{2}\right\}>0$
and choose
\[
 A\ge\max\left\{
 \sup_jw_j(R),\,
 \frac{C_0^2}{2(a-d^2)}
 \right\}.
\]
For $\psi_w(r)=Ae^{-d(r-R)}$,
\[
 \begin{aligned}
 (-\Delta+\alpha_j)\psi_w
 &=\left(\alpha_j-d^2+\frac{(N-1)d}{r}\right)
   \psi_w\ge(a-d^2)Ae^{-d(r-R)}\\
 &\ge\frac12C_0^2e^{-(r-R)}
 \ge\frac12v_j(r)^2
 \end{aligned}
\]
for $r\ge R$, where $d\le1$ is used.
Exterior comparison therefore gives
$w_j(r)\le Ae^{-d(r-R)}$ for $r\ge R$.
The same estimates pass to the limit.
Interior gradient estimates on unit balls,
applied to the two equations, now give
\[
 v_j(x)+w_j(x)+|\nabla v_j(x)|+|\nabla w_j(x)|
 \le Ce^{-c|x|}
\]
with constants independent of all sufficiently
large $j$.

Combined with local $C^2$ convergence, these
bounds yield convergence in $H^1(\R^N)^2$
and $L^\infty(\R^N)^2$. They also imply
convergence of $v_j,w_j$ and their quadratic
products in $L^q(\R^N)$ for every $1<q<\infty$. The difference equations are
\[
 (-\Delta+1)(v_j-v_*)
 =v_jw_j-v_*w_*
\]
and
\[
 (-\Delta+\alpha_*)(w_j-w_*)
 ={}\frac12(v_j^2-v_*^2)+(\alpha_*-\alpha_j)w_j.
\]
The right-hand sides converge to zero in
$L^q(\R^N)$ for every $1<q<\infty$.
Since $\alpha_*>0$, the global elliptic
estimates give
\[
 \|v_j-v_*\|_{W^{2,q}}
 +\|w_j-w_*\|_{W^{2,q}}\longrightarrow0.
\]
In particular, $(v_*,w_*)\in H^1(\R^N)^2$,
and \eqref{eq:compactness-convergence} follows.

\medskip
\noindent\textbf{Step 4. Uniform decay for all solutions.}
We claim that there exists $R_0>0$, depending
only on $N,K$, such that every centered positive
finite-energy solution with $\alpha\in K$ satisfies $ w(r)\le\frac12,\,r\ge R_0.$
Otherwise, by radial monotonicity, we could
choose solutions $(v_j,w_j)$ with $\alpha_j\in K$
such that $ w_j(j)>\frac12.$
Steps~1--2 give a subsequence converging locally
to a positive radial solution $(v_*,w_*)$
satisfying $w_*(r)\to0$.
Choose a fixed $R>0$ with $w_*(R)<1/4$.
For sufficiently large $j>R$,
radial monotonicity gives
$w_j(R)\ge w_j(j)>\frac12$,
contradicting $w_j(R)\to w_*(R)<1/4$.
The claimed radius $R_0$ therefore exists.

The uniform $L^\infty$ bound from
Lemma~\ref{lem:bounds} and the exterior
comparison in Step~3, now applied from $R_0$,
give constants $C,c>0$ depending only on
$N,K$ such that
$v(r)+w(r)\le Ce^{-cr}$
for every solution in the stated parameter range.
Interior gradient estimates, with the uniform
bounds for $\alpha$, give the same estimate for
$|\nabla v|+|\nabla w|$.
This proves \eqref{eq:uniform-exponential}.
\end{proof}

\subsection{Local branches and the equal-mass equation}

We combine the compactness in
Proposition~\ref{prop:compactness} with radial
nondegeneracy to continue positive solutions in
$\alpha$, following the continuation argument of
Lopes~\cite[Theorem~2.1]{Lopes09}.
At $\alpha=1$, Hayashi, Ozawa and Tanaka
\cite[Theorem~7.1]{HOT} established uniqueness
of ground states. The component comparison in
Lemma~\ref{lem:comparison}, together with scalar
uniqueness~\cite{Kwong}, gives uniqueness among
all positive finite-energy solutions.
We record this result before constructing the
local solution branches.

\begin{lemma}
\label{lem:sync}
Let $1\le N\le5$. Every positive finite-energy
solution of \eqref{eq:system} with $\alpha=1$
is a translate of $(\sqrt2Q,Q)$, where $Q$
is the unique positive centered radial solution
in $H^1(\R^N)$ of
\[
 -\Delta Q+Q=Q^2\qquad\text{in }\R^N.
\]
\end{lemma}

\begin{proof}
Set $u=v/\sqrt2$. By Lemma~\ref{lem:comparison},
$u=w$ when $\alpha=1$. Thus
$-\Delta w+w=w^2$.
By Lemma~\ref{lem:elliptic}, $w$ is radial and
strictly decreasing after translation.
For $2\le N\le5$, uniqueness follows from
Kwong's theorem~\cite{Kwong}, since the exponent
$p=2$ is subcritical. For $N=1$, the unique
centered positive solution is
$Q(x)=\frac32\operatorname{sech}^2(x/2)$,
as follows from the first integral
$(Q')^2=Q^2-\frac23Q^3$ and uniqueness of the
initial-value problem. Hence $(v,w)$ is a
translate of $(\sqrt2Q,Q)$.
\end{proof}

Although positivity is not an open condition in the
unweighted Sobolev spaces on $\R^N$, the equations
ensure that the local branch obtained by the implicit
function theorem remains positive. We verify this
property together with invertibility in the required
Banach spaces.

\begin{lemma}
\label{lem:IFT}
Let $1\le N\le5$, $\alpha_0>0$, and let
$U_0=(v_0,w_0)$ be a centered positive finite-energy
solution of \eqref{eq:system}. Suppose that
\[
 \ker\cL_{\alpha_0,U_0}
 \cap H^2_{\mathrm{rad}}(\R^N)^2=\{0\}.
\]
For every finite $q>\max\{N,2\}$, set
$X_q=\bigl(H^2_{\mathrm{rad}}(\R^N) \cap W^{2,q}_{\mathrm{rad}}(\R^N)\bigr)^2$.
There exist $\varepsilon>0$, a neighborhood
$\mathcal V_q$ of $U_0$ in $X_q$, and a smooth map
\[
 (\alpha_0-\varepsilon,\alpha_0+\varepsilon)
 \longrightarrow X_q,\qquad
 \alpha\longmapsto U_\alpha,
\]
such that $U_\alpha$ is the unique radial solution
of \eqref{eq:system} in $\mathcal V_q$ at parameter
$\alpha$. Moreover, each $U_\alpha$ is a centered
positive finite-energy solution.
\end{lemma}

\begin{proof}
Let
$Y_q=\bigl(L^2_{\mathrm{rad}}(\R^N) \cap L^q_{\mathrm{rad}}(\R^N)\bigr)^2$,
equipped with the intersection norm, as is $X_q$.
We divide the proof into four steps.

\medskip
\noindent\textbf{Step 1. The nonlinear map.}
Define
\[
 \mathcal F(\alpha,v,w)
 =\bigl(-\Delta v+v-vw,-\Delta w+\alpha w-\tfrac12v^2\bigr).
\]
Since $q>N$, Sobolev embedding gives
$W^{2,q}(\R^N)\hookrightarrow L^\infty(\R^N)$.
For $f,g\in H^2\cap W^{2,q}$,
$\|fg\|_2\le\|f\|_\infty\|g\|_2$ and $\|fg\|_q\le\|f\|_\infty\|g\|_q$.
Consequently, $\mathcal F$ is a smooth map
from $(0,\infty)\times X_q$ into $Y_q$, and $ D_U\mathcal F(\alpha_0,U_0)
 =\cL_{\alpha_0,U_0}.$

\medskip
\noindent\textbf{Step 2. Invertibility on radial $H^2$.}
By Lemma~\ref{lem:elliptic}, $v_0,w_0$ are
bounded and tend to zero at infinity.
Multiplication by either function is compact
from $H^2(\R^N)$ to $L^2(\R^N)$.
Indeed, Rellich compactness applies on bounded
balls, and the supremum of the multiplier
outside a large ball tends to zero. Thus $\cL_{\alpha_0,U_0}$ is a compact
perturbation of
$\operatorname{diag}(-\Delta+1,-\Delta+\alpha_0)$
as an operator from $H^2_{\mathrm{rad}}(\R^N)^2$
to $L^2_{\mathrm{rad}}(\R^N)^2$.
The diagonal operator is an isomorphism.
Hence $\cL_{\alpha_0,U_0}$ is Fredholm of
index zero. Its kernel is trivial by assumption,
so it is an isomorphism, with $ \|Z\|_{H^2}\le C\|f\|_2$
for every radial $f\in L^2(\R^N)^2$ and
$Z=\cL_{\alpha_0,U_0}^{-1}f$.

\medskip
\noindent\textbf{Step 3. Invertibility on $X_q$.}
Let $f=(f_1,f_2)\in Y_q$ and
$Z=(z_1,z_2)\in H^2_{\mathrm{rad}}(\R^N)^2$
be the solution obtained in Step~2. Then
\[
 (-\Delta+1)z_1=f_1+w_0z_1+v_0z_2,\quad
 (-\Delta+\alpha_0)z_2=f_2+v_0z_1.
\]

Set $p=\min\{q,3\}$. Since $1\le N\le5$
and $q>\max\{N,2\}$, we have
$2<p\le q$ and $p>N/2$.
Moreover,
\[
 H^2(\R^N)\hookrightarrow L^p(\R^N),
 \qquad
 L^2(\R^N)\cap L^q(\R^N)
 \hookrightarrow L^p(\R^N).
\]
The preceding equations and the global
$L^p$ elliptic estimates give
\[
 \|Z\|_{W^{2,p}}
 \le C\bigl(\|f\|_{L^p}+\|Z\|_{L^p}\bigr)
 \le C\|f\|_{Y_q}.
\]
Since $p>N/2$, Sobolev embedding yields $ \|Z\|_\infty\le C\|f\|_{Y_q}.$
Together with the $L^2$ estimate, interpolation
gives $ \|Z\|_{L^q}\le C\|f\|_{Y_q}.$
Applying the global $L^q$ estimates to the
two equations once more, we obtain
\[
 \|Z\|_{W^{2,q}}
 \le C\bigl(\|f\|_{L^q}+\|Z\|_{L^q}\bigr)
 \le C\|f\|_{Y_q}.
\]
Consequently, $ \|Z\|_{X_q}\le C\|f\|_{Y_q},$
and $\cL_{\alpha_0,U_0}:X_q\to Y_q$
is an isomorphism.

The implicit function theorem now gives
$\varepsilon>0$, a neighborhood $\mathcal V_q$
of $U_0$, and a unique smooth local branch
$\alpha\mapsto U_\alpha=(v_\alpha,w_\alpha)$
in $X_q$. Shrinking $\varepsilon$ if necessary,
we may assume $\alpha>0$ throughout the branch.

\medskip
\noindent\textbf{Step 4. Positivity and centering.}
By Lemma~\ref{lem:elliptic}, $v_0,w_0$ are
strictly positive and decay at infinity.
Choose $R>0$ such that $ w_0(x)<\frac14,\, |x|\ge R.$
Since $q>N$, convergence in $X_q$ implies
uniform convergence. After reducing
$\varepsilon$, we have
\[
 v_\alpha>0\quad\text{on }\overline B_R,
 \qquad
 w_\alpha<\frac12\quad\text{on }\R^N\setminus B_R.
\]

The second equation and uniqueness of the
$H^2$ resolvent solution give
$w_\alpha =\frac12\cR_\alpha(v_\alpha^2)>0$ on $\R^N$,
since $v_\alpha$ is not identically zero
and $G_\alpha$ is strictly positive. Let $v_\alpha^-=\max\{-v_\alpha,0\}$.
Then $v_\alpha^-\in H^1(\R^N)$ and
$v_\alpha^-=0$ on $B_R$. Testing $ -\Delta v_\alpha+(1-w_\alpha)v_\alpha=0$
with $-v_\alpha^-$ gives
\[
 \begin{aligned}
 0
 &=\int_{\R^N}
 \left(|\nabla v_\alpha^-|^2
 +(1-w_\alpha)(v_\alpha^-)^2\right)\dd x\ge\int_{\R^N}
 \left(|\nabla v_\alpha^-|^2
 +\frac12(v_\alpha^-)^2\right)\dd x.
 \end{aligned}
\]
Thus $v_\alpha^-=0$. Since
$v_\alpha\ge0$ is nontrivial, the strong
maximum principle gives $v_\alpha>0$.

Both components are radial about the origin.
Lemma~\ref{lem:elliptic} gives strict radial
decrease about their common maximum point.
Radial symmetry about the origin forces this
point to be the origin. Hence $U_\alpha$ is
centered and positive. Since $U_\alpha\in X_q$,
it also has finite energy.
\end{proof}

\subsection{Completion of the proof}

Compactness of centered positive solutions and local
radial invertibility imply that the number of such
solutions is constant in $\alpha$. We complete the
uniqueness proof by counting the solutions at
$\alpha=1$. The same compactness also gives a
uniform lower bound for the constrained quadratic
form on compact parameter intervals.

\begin{proof}[\textbf{Proof of Theorem~\ref{thm:main}}.]
\noindent\textbf{Step 1. Existence and spectral properties.}
Existence, radial symmetry, regularity, and exponential
decay follow from Lemma~\ref{lem:elliptic}.
Lemma~\ref{lem:complete-monotonicity} gives the
strict complete monotonicity of both components.

Proposition~\ref{prop:all-parameter-source}
and Lemma~\ref{lem:source-cumulative} give
$\Gamma(r)<0$ for every $r>0$. Proposition~
\ref{prop:criterion} then establishes radial
coercivity, radial Morse index one, and a trivial
radial kernel for $\cS_{\alpha,U}$.
By Proposition~\ref{prop:schur}, the radial restriction
of $\cL_{\alpha,U}$ also has Morse index one and a trivial
kernel.
Proposition~\ref{prop:angular} shows that the
first angular sector is nonnegative, with kernel
generated by the translation derivatives, and
that all higher sectors are strictly positive.
For $N=1$, the corresponding conclusion follows
from the odd-sector estimate in that proposition.
Consequently,
\[
 \ind\cL_{\alpha,U}=1,
 \qquad
 \ker\cL_{\alpha,U}
 =\spanop\{
 (\partial_{x_j}v,\partial_{x_j}w):
 1\le j\le N\}.
\]

\medskip
\noindent\textbf{Step 2. Global uniqueness and smooth dependence.}
Fix a finite $q>\max\{N,2\}$, and let
$\mathscr P_\alpha$ denote the set of centered
positive finite-energy solutions in $X_q$.
Existence gives $\mathscr P_\alpha\ne\varnothing$.

For each $\alpha_0>0$,
Proposition~\ref{prop:compactness} shows that
$\mathscr P_{\alpha_0}$ is compact in $X_q$.
By Lemma~\ref{lem:IFT}, every member is isolated
in this set. Hence $\mathscr P_{\alpha_0}$ is finite.
We may therefore define
$m(\alpha)=\#\mathscr P_\alpha$, with $1\le m(\alpha)<\infty$.

We show that $m$ is locally constant.
Fix $\alpha_0>0$ and write
$\mathscr P_{\alpha_0} =\{U_0^{(1)},\ldots,U_0^{(m)}\}$, with $m=m(\alpha_0)$.
By Lemma~\ref{lem:IFT}, there are pairwise
disjoint neighborhoods
$\mathcal V_1,\ldots,\mathcal V_m$ in $X_q$
and $\varepsilon>0$ such that each
$\mathcal V_k$ contains exactly one positive
solution at every
$\alpha\in(\alpha_0-\varepsilon,
\alpha_0+\varepsilon)$.

After reducing $\varepsilon$, these are
all the centered positive solutions.
Otherwise, there would exist
$\alpha_j\to\alpha_0$ and
$U_j\in\mathscr P_{\alpha_j}$ such that $U_j\notin\bigcup_{k=1}^m\mathcal V_k.$
By Proposition~\ref{prop:compactness}, a
subsequence converges in $X_q$ to some
$U_*\in\mathscr P_{\alpha_0}$.
Thus $U_*=U_0^{(k)}$ for some $k$, and
$U_j\in\mathcal V_k$ for all sufficiently
large $j$, a contradiction.
Hence
$m(\alpha)=m(\alpha_0)$ for $\alpha$ sufficiently close to $\alpha_0$.

Since $(0,\infty)$ is connected and
Lemma~\ref{lem:sync} gives $m(1)=1$,
we conclude that $ m(\alpha)=1,\,\alpha>0.$
Every positive finite-energy solution is radial
after translation, so uniqueness of centered
solutions gives uniqueness modulo translations.
The local branches from Lemma~\ref{lem:IFT}
agree by uniqueness. Thus the centered solution
$U_\alpha$ depends smoothly on $\alpha$
as an $X_q$-valued map for every finite
$q>\max\{N,2\}$.

\medskip
\noindent\textbf{Step 3. Uniform constrained coercivity.}
Let $K\Subset(0,\infty)$. We prove that there
exists $c_K>0$ such that
\[
 \mathfrak s_{\alpha,U_\alpha}[h]
 \ge c_K\|h\|_{H^1}^2,
 \qquad \alpha\in K,\quad h\in T_{U_\alpha}.
\]
Suppose otherwise. By Proposition~\ref{prop:criterion},
we may choose $\alpha_j\in K$ and
$h_j\in T_{U_{\alpha_j}}$ such that $ \|h_j\|_{H^1}=1,\,
 \mathfrak s_{\alpha_j,U_{\alpha_j}}[h_j]
 \rightarrow0.$
Passing to a subsequence, compactness gives
\[
 \alpha_j\to\alpha_*\in K,\qquad
 U_{\alpha_j}\to U_{\alpha_*}\quad\text{in }X_q,
\]
while $h_j\rightharpoonup h$ in
$H^1_{\mathrm{rad}}(\R^N)$.

For brevity, write
$v_j=v_{\alpha_j}$, $w_j=w_{\alpha_j}$,
$v_*=v_{\alpha_*}$, and $w_*=w_{\alpha_*}$.
Since $v_j,w_j\to v_*,w_*$ uniformly and
$v_*,w_*$ tend to zero at infinity, local
Rellich compactness and uniform control of the
tails give
\[
 \sqrt{w_*}\,h_j\to\sqrt{w_*}\,h
 \quad\text{in }L^2(\R^N),\qquad
 v_*h_j\to v_*h
 \quad\text{in }L^2(\R^N).
\]
Consequently,
\[
 \int_{\R^N}w_jh_j^2\dd x
 \longrightarrow
 \int_{\R^N}w_*h^2\dd x,\qquad
 v_jh_j\longrightarrow v_*h
 \quad\text{in }L^2(\R^N).
\]

The resolvent identity gives
\[
 \|\cR_{\alpha_j}-\cR_{\alpha_*}\|_{L^2\to L^2}
 \le\frac{|\alpha_j-\alpha_*|}
 {\alpha_j\alpha_*}\longrightarrow0.
\]
It follows that
\[
 \langle v_jh_j,
 \cR_{\alpha_j}(v_jh_j)\rangle\longrightarrow
 \langle v_*h,\cR_{\alpha_*}(v_*h)\rangle.
\]
Moreover,
$v_jw_j\to v_*w_*$ in $L^2(\R^N)$.
Passing to the limit in
$\int_{\R^N}v_jw_jh_j\dd x=0$
therefore gives $h\in T_{U_{\alpha_*}}$. Using $\|h_j\|_{H^1}=1$, we have
\[
 \begin{aligned}
 \mathfrak s_{\alpha_j,U_{\alpha_j}}[h_j]
 =1-\int_{\R^N}w_jh_j^2\dd x
 -\langle v_jh_j,
 \cR_{\alpha_j}(v_jh_j)\rangle.
 \end{aligned}
\]
Since the left-hand side tends to zero,
the preceding convergence yields
\[
 \int_{\R^N}w_*h^2\dd x
 +\langle v_*h,\cR_{\alpha_*}(v_*h)\rangle=1.
\]
In particular, $h\ne0$. By weak lower semicontinuity,
$\|h\|_{H^1}^2\le1$. Hence
\[
 \begin{aligned}
 \mathfrak s_{\alpha_*,U_{\alpha_*}}[h]
 &=\|h\|_{H^1}^2
 -\int_{\R^N}w_*h^2\dd x-\langle v_*h,
 \cR_{\alpha_*}(v_*h)\rangle=\|h\|_{H^1}^2-1\le0.
 \end{aligned}
\]
This contradicts the strict coercivity of
$\mathfrak s_{\alpha_*,U_{\alpha_*}}$
on $T_{U_{\alpha_*}}$, established in
Proposition~\ref{prop:criterion}.
Thus $c_K>0$ exists, proving
\eqref{eq:main-coercivity} and completing
the proof.
\end{proof}

\section{AI disclosure}

This project originated from the uniqueness problem
for positive solutions of \eqref{eq:system}
with general $\alpha>0$, raised in \cite{ZZS}
and later recorded as a conjecture in \cite{WS}.
Our initial attempts did not provide the estimates
needed to establish radial nondegeneracy for all
positive parameters. The proof was subsequently
developed through repeated discussions with
OpenAI(Chatgpt-6). The authors proposed approaches,
examined difficulties in preliminary arguments,
and iteratively developed the resulting estimates.
These discussions contributed mathematical ideas,
technical calculations, and refinements of the
proofs, leading to the results presented here.

OpenAI was also used to assist in checking
calculations, identifying possible gaps, and
improving the exposition. All mathematical
arguments retained in the final manuscript have
been independently checked and rewritten by the
authors, who take full responsibility for the
correctness and content of the paper.

\medskip
\noindent\textbf{Conflict of interest.}
The authors declare no conflict of interest.

\medskip
\noindent\textbf{Data availability.}
No datasets were generated or analyzed during this study.

\end{document}